\documentclass[11pt,a4paper]{article}

\usepackage[margin=1in]{geometry}
\usepackage{setspace}
\usepackage{amsmath,amssymb,amsthm,mathtools}
\usepackage{graphicx}
\usepackage{booktabs}
\usepackage{array}
\usepackage{makecell}
\usepackage{placeins}
\usepackage{enumitem}
\usepackage{microtype}
\usepackage[font=small,labelfont=bf]{caption}
\usepackage[numbers,sort&compress]{natbib}
\usepackage[colorlinks=true,citecolor=blue,linkcolor=blue,urlcolor=blue]{hyperref}

\numberwithin{equation}{section}

\usepackage{aliascnt}

\theoremstyle{plain}
\newtheorem{theorem}{Theorem}[section]

\newaliascnt{lemma}{theorem}
\newtheorem{lemma}[lemma]{Lemma}
\aliascntresetthe{lemma}

\theoremstyle{definition}
\newaliascnt{assumption}{theorem}
\newtheorem{assumption}[assumption]{Assumption}
\aliascntresetthe{assumption}

\newaliascnt{definition}{theorem}
\newtheorem{definition}[definition]{Definition}
\aliascntresetthe{definition}

\usepackage[nameinlink,noabbrev,capitalise]{cleveref}
\crefname{theorem}{Theorem}{Theorems}
\Crefname{theorem}{Theorem}{Theorems}
\crefname{lemma}{Lemma}{Lemmas}
\Crefname{lemma}{Lemma}{Lemmas}
\crefname{assumption}{Assumption}{Assumptions}
\Crefname{assumption}{Assumption}{Assumptions}
\crefname{definition}{Definition}{Definitions}
\Crefname{definition}{Definition}{Definitions}
\crefname{table}{Table}{Tables}
\Crefname{table}{Table}{Tables}

\newcommand{\X}{X}
\newcommand{\Xa}{X_{\alpha}}
\newcommand{\Basin}{\mathcal{B}(\Gamma)}
\newcommand{\C}{\mathbb{C}}
\newcommand{\R}{\mathbb{R}}

\newcommand{\Z}{\mathbb{Z}}
\newcommand{\PhiFlow}{\Phi}
\newcommand{\Gam}{\Gamma}
\newcommand{\restr}[2]{\left.#1\right|_{#2}}
\newcommand{\spec}{\sigma}
\newcommand{\Ker}{\operatorname{Ker}}
\newcommand{\dist}{\operatorname{dist}}
\newcommand{\dd}{\,\mathrm{d}}
\newcommand{\Pret}{\mathcal P}
\newcommand{\fig}[1]{\includegraphics[width=\textwidth]{figures/#1}}

\title{Koopman Amplitudes and Floquet Asymptotics\\ of Oscillatory Reaction--Diffusion Patterns}
\author{%
Yuanchao Xu\thanks{%
Corresponding author. E-mail: \href{mailto:xu.yuanchao.3a@kyoto-u.ac.jp}{\texttt{xu.yuanchao.3a@kyoto-u.ac.jp}}.%
}\\[0.35em]
{\small Department of Mathematics}\\[-0.05em]
{\small Graduate School of Science, Kyoto University}\\[-0.05em]
{\small Kitashirakawa Oiwake-cho, Sakyo-ku, Kyoto 606-8502, Japan}}
\date{}

\begin{document}
\maketitle

\begin{abstract}
Phase--amplitude reduction describes a stable oscillatory pattern by its asymptotic phase and by amplitudes that measure how strongly a state excites the transverse Floquet modes. For reaction--diffusion systems these amplitudes have so far been introduced formally. We compute phase and amplitude for three patterns on rectangles and test one theorem rate by rate. The examples are a diffusive Stuart--Landau equation, an oscillating FitzHugh--Nagumo stripe and the Brusselator, whose slowest modes are phase diffusion, breathing and amplitude relaxation. If the slowest transverse multiplier $\mu_\star$ is real and simple, its amplitude is the unique normalized continuously differentiable Koopman eigenfunctional on the whole basin of attraction, and forward returns approximate it with an error that decreases by the factor $a=|\mu_\star|$ per period. Every solution equals the phase-shifted periodic orbit plus the amplitude times the slowest Floquet mode, up to a remainder that decays per period by any factor larger than $\max\{\rho_f,a^2\}$, where $\rho_f$ is the largest modulus of the other transverse multipliers. Two solutions approach each other faster than the slowest mode exactly when their phases and amplitudes agree. Of the $97$ decay factors fitted for the three examples, $94$ agree with the predictions to within five percent and $80$ to within one percent; the other three are explained by a small amplitude and by fit windows that are not yet asymptotic. The phase follows from the crossing times of a single local probe signal, the amplitude from the states at these crossings, and a mean-field detector that is blind to the slowest mode records the square of the amplitude. The size of the rectangle decides which mode the amplitude measures in the Brusselator, and how wide the FitzHugh--Nagumo stripe can be before its fronts become laterally unstable.
\end{abstract}


\section{Introduction}
\label{sec:introduction}

Sustained oscillations of spatially extended media, such as chemical waves, oscillating spots and pulsating fronts, are described by time-periodic solutions of reaction--diffusion equations. When such an oscillation is stable, every nearby state converges to it up to a shift in time, and this shift defines the asymptotic phase of the state \cite{guckenheimer1975}. Phase reduction replaces the full dynamics by the phase alone and has become the standard tool for synchronization and weak forcing of limit-cycle oscillators \cite{kuramoto1984,pikovsky2001,nakao2016review}. Nakao, Yanagita and Kawamura extended it to oscillatory patterns of reaction--diffusion systems \cite{nakao2014}. The phase records which point of the periodic orbit a state follows at large times. It does not record how the state approaches the orbit. Phase--amplitude reduction adds amplitude coordinates, also called isostable coordinates, which decay exponentially at the rates of the transverse Floquet multipliers \cite{wilsonmoehlis2016,shirasaka2017,mauroymezic2018,wilsonermentrout2018,wilson2020}. In the language of operator theory, phase and amplitudes are Koopman eigenfunctions, that is, observables whose values along every trajectory are exact exponential functions of time \cite{mauroy2013,mezic2020}.

For reaction--diffusion systems, phase and amplitude functionals were introduced by Nakao and Mezi\'c \cite{nakaomezic2018,nakao2020} and by Nakao \cite[Section~2.3]{nakao2021phase}, together with the adjoint equations for their gradients on the periodic orbit. In these works the amplitude functional is assumed to exist. Its existence and uniqueness, the meaning of the relation ``state $\approx$ orbit $+$ amplitude $\times$ Floquet mode'' far from the orbit, and the accuracy of practical formulas for its computation were left open. Wilson and Moehlis formulated isostable reduction for partial differential equations near stable stationary solutions and noted that convergence to a periodic orbit would require an adaptation of the method \cite{wilsonmoehlis2016pde}. Here the word amplitude does not refer to the size of the oscillation. In the examples below the slowest mode is a phase-diffusion mode, the amplitude relaxation of a uniform oscillation, or the breathing of a stripe, and the amplitude measures how strongly an initial state excites this mode.

Rigorous results exist in neighboring settings. In finite dimensions, global Koopman eigenfunctions near stable equilibria and periodic orbits were constructed in \cite{lanmezic2013,kvalheim2021}, and the parametrization method gives phase--amplitude coordinates with algorithms \cite{guillamon2009,huguet2013,castejon2013,perezcervera2020}. In Banach spaces, Buza obtained smooth invariant foliations and Koopman eigenfunctions near stable equilibria of semiflows \cite{buza2025}, and spectral submanifolds with an invariant foliation near periodic orbits of the Navier--Stokes equations \cite{buza2024ssm}. For periodic orbits of parabolic equations, convergence with an asymptotic phase is classical \cite{henry1981}, and invariant foliations and the regularity of isochron maps are treated in \cite{chenhaletan1997,blz2000,adams2024}. The relation between the state and the amplitude appears formally, to first order in \cite{wilsonermentrout2018,nakao2021phase} and to second order in \cite{wilson2020}, and as a spectral expansion without remainder estimates in \cite{mezic2020}.

In this paper we compute the phase and the amplitude of three oscillatory patterns on rectangles and test, rate by rate, what one theorem predicts about them. Let $\mu_\star=e^{\lambda_\star T}$ be the slowest transverse Floquet multiplier of a periodic orbit of period $T$, let $a=|\mu_\star|$, and let $\rho_f$ be the largest modulus of the other transverse multipliers. If $\mu_\star$ is real and simple, \cref{thm:main} makes three statements. (i)~The amplitude $\psi$ exists on the whole basin of attraction, is unique, and is the limit of the forward-return formula by which amplitudes are computed, with an error of order $a^m$ after $m$ periods. (ii)~Every solution equals the phase-shifted periodic orbit plus $e^{\lambda_\star t}\psi$ times the slowest Floquet vector, up to a remainder of order $\eta^{t/T}$ for every $\eta>\max\{\rho_f,a^2\}$, whose leading part $e^{2\lambda_\star t}\psi^2w$ is explicit when $\rho_f<a^2$. (iii)~Two solutions have equal phase and equal amplitude if and only if their distance is $o(a^{t/T})$. To our knowledge, these statements were not available for periodic orbits of reaction--diffusion systems; their relation to the results cited above is discussed in \cref{app:proofs}.

The examples are the diffusive Stuart--Landau equation, the oscillating spot of the FitzHugh--Nagumo model of \cite{nakao2014,nakao2021phase}, extended to a stripe, and the Brusselator, the standard model of an oscillating chemical reaction \cite{prigogine1968}, with the three kinds of slowest mode mentioned above. They realize both regimes of the remainder, $\rho_f<a^2$ in the first two and $\rho_f>a^2$ in the Brusselator, and on a larger rectangle the Brusselator exchanges its slowest mode and its regime. In three of the four cases the second transverse mode varies along the second direction, so that $\rho_f$ has no counterpart on an interval, and the FitzHugh--Nagumo stripe is stable only on narrow rectangles. The computations test the theorem directly and through formulas for the measurement of phase and amplitude, which follow from it in a few lines and are derived where they are tested. These formulas give the phase from the crossing times of a probe signal and from the linear isochron, the amplitude from the states at these crossings and from a single snapshot, and a mean-field observable that records the square of the amplitude. Of the $97$ decay factors fitted for the three examples, with the smaller Brusselator rectangle, $94$ agree with the predictions to within five percent and $80$ to within one percent. The deviations are caused by a small amplitude, by fit windows that are not yet asymptotic and by numerical floors, and they are explained in \cref{sec:results}.

The scope is as follows. The spatial domain is bounded, so that the transverse spectrum has a gap; on unbounded domains the decay is algebraic \cite{gallayscheel2011}. The multiplier one is simple. This excludes continuous symmetries that move the orbit transversally, such as translations of a pattern under periodic boundary conditions, which produce traveling waves and traveling breathers \cite{arai2025}. A symmetry that maps the orbit into itself, such as the rotation $W\mapsto e^{i\phi}W$ of the Stuart--Landau equation, is allowed. A slowest complex pair of multipliers does not occur in our examples and is not considered.

\Cref{sec:theory} states the setting and the main theorem, \cref{sec:models} describes the models and the numerical method, \cref{sec:results} presents the numerical results, and \cref{sec:interpretation} interprets them physically. The functional setting and all proofs are in \cref{app:setting,app:proofs}, and numerical details in \cref{app:numerics}. Jupyter notebooks that reproduce every figure and table are publicly available (see Code availability).

\section{Phase, amplitude and the main result}
\label{sec:theory}

\subsection{Setting}

We consider reaction--diffusion systems on an interval $\Omega=(0,L)$ or a rectangle $\Omega=(0,L_x)\times(0,L_y)$, with no-flux boundary conditions,
\begin{equation}
    \partial_t u=\mathcal D\,\Delta u+F(u)\quad\text{in }\Omega,\qquad \text{normal derivative of }u=0\ \text{on }\partial\Omega,
    \label{eq:rd}
\end{equation}
where $u(x,t)\in\R^n$, $\mathcal D$ is a diagonal matrix with positive entries and $F$ is a polynomial, possibly depending on $x$. The state space is $H^1(0,L;\R^n)$ on an interval and the fractional Sobolev space $H^{2\alpha}(\Omega;\R^n)$, $\tfrac12<\alpha<\tfrac34$, on a rectangle (\cref{app:setting}); in both cases states are continuous functions of $x$. Equation \eqref{eq:rd} defines a semiflow $\PhiFlow^t$, $t\ge0$, on an open subset of this space, and $(t,u)\mapsto\PhiFlow^tu$ is smooth at positive times \cite[Corollary~3.4.6]{henry1981}. The results hold for semilinear parabolic equations with a $C^r$ nonlinearity, $r\ge2$, in the setting of \cref{app:setting}; for \eqref{eq:rd} every $r$ is admissible. In the computations, norms of states are $H^1$ norms; they are bounded by the norms of the state space, so the rates of \cref{thm:main} are upper bounds for them.

Let $\gamma$ be a nonstationary periodic solution of minimal period $T$, with orbit $\Gam=\gamma(\R)$, reference point $u_\star=\gamma(0)$, frequency $\omega=2\pi/T$ and basin of attraction $\Basin=\{u:\dist(\PhiFlow^tu,\Gam)\to0\}$. The linearized evolution along the orbit is $\mathcal V(t,s)=D\PhiFlow^{t-s}(\gamma(s))$ for $t>s$, and the monodromy operator is $M_0=\mathcal V(T,0)$. Since $M_0\dot\gamma(0)=\dot\gamma(0)$, $M_0$ induces an operator $\overline M_0$ on the quotient by the direction of the orbit. The elements of $\spec(\overline M_0)$ are the \emph{transverse Floquet multipliers}. For \eqref{eq:rd}, $M_0$ is compact, so they are isolated eigenvalues of finite multiplicity that can accumulate only at zero.

\begin{assumption}[Transverse stability and a dominant multiplier]
\label{ass:transverse-stability}
The spectral radius $\rho(\overline M_0)$ is less than one, and $\overline M_0$ has a nonzero algebraically simple eigenvalue $\mu_\star$ with
\[
    |\mu_\star|>\rho_f\coloneqq\sup\{|\nu|:\nu\in\spec(\overline M_0)\setminus\{\mu_\star\}\}.
\]
\end{assumption}

The multiplier $\mu_\star$ is the slowest transverse multiplier. It is real, because nonreal multipliers come in conjugate pairs of equal modulus. We write
\[
    a\coloneqq|\mu_\star|,\qquad \rho_f<a<1,
\]
and fix a real eigenvector $e_\star$ and a real left eigenfunctional $q_\star$ of $M_0$ with $M_0e_\star=\mu_\star e_\star$, $q_\star\circ M_0=\mu_\star q_\star$ and $q_\star(e_\star)=1$; the choice of $q_\star$ fixes the normalization of the amplitude. In all examples below $\mu_\star>0$, and $\lambda_\star\coloneqq T^{-1}\log\mu_\star$ is the Floquet exponent of the slowest mode. If $\mu_\star<0$, the exponent is complex, with $e^{\lambda_\star T}=\mu_\star$, and the statements below hold with the modifications described in \cref{app:setting}. The \emph{Floquet vector} of $\mu_\star$ is
\begin{equation}
    v(s)\coloneqq e^{-\lambda_\star s}\,\mathcal V(s,0)e_\star\qquad(s>0),
    \label{eq:floquet-vector}
\end{equation}
which is $T$-periodic, because $\mathcal V(s+T,0)e_\star=\mu_\star\mathcal V(s,0)e_\star$, and is extended periodically to all $s$, so that $v(0)=e_\star$.

\subsection{Phase and amplitude}

Under \cref{ass:transverse-stability} the basin $\Basin$ is open, and every state in it has an asymptotic phase, that is, there is a unique map $\Theta:\Basin\to\R/(T\Z)$ such that
\begin{equation}
    \|\PhiFlow^t u-\gamma(t+\Theta(u))\|\longrightarrow 0
    \qquad (t\to\infty)
    \label{eq:phase-tracking}
\end{equation}
for every $u\in\Basin$. The map $\Theta$ is $C^r$, and
\begin{equation}
    \Theta(\PhiFlow^t u)=\Theta(u)+t\pmod{T}\quad(t\ge0),\qquad
    \Theta(\gamma(s))=s\pmod{T}.
    \label{eq:phase-shift}
\end{equation}
For parabolic equations the convergence with an asymptotic phase is classical \cite[Theorem~8.2.3]{henry1981}. \Cref{lem:phase} in \cref{app:proofs} gives a proof that includes the regularity of $\Theta$. The isochron of the reference point is $\Sigma=\Theta^{-1}(0)$. By \eqref{eq:phase-shift} the period map sends it into itself, and we write $P=\restr{\PhiFlow^T}{\Sigma}$.

\begin{definition}
\label{def:eigenfunctional}
Let $\mathcal U$ be a forward invariant set of states. A function $\psi:\mathcal U\to\C$, not identically zero, is a \emph{Koopman eigenfunctional} with exponent $\lambda$ if
\begin{equation}
    \psi(\PhiFlow^tu)=e^{\lambda t}\psi(u)\qquad\text{for all }u\in\mathcal U,\ t\ge0 .
    \label{eq:global-koopman-equation}
\end{equation}
A Koopman eigenfunctional on $\Basin$ with exponent $\lambda_\star$ is \emph{normalized} if it is $C^1$ and $D\psi(u_\star)=q_\star$.
\end{definition}

The term eigenfunctional emphasizes that the argument is a spatial pattern \cite{nakao2020}. An eigenfunctional with $e^{\lambda T}\ne1$ vanishes on $\Gam$. By \eqref{eq:phase-shift}, $e^{i\omega\Theta}$ is an eigenfunctional with exponent $i\omega$. The \emph{amplitude} is the normalized eigenfunctional with exponent $\lambda_\star$.

\subsection{Main result}
\label{sec:main-result}

\begin{theorem}[Koopman amplitude and Floquet asymptotics]
\label{thm:main}
Let \cref{ass:transverse-stability} hold.
\begin{enumerate}[label=(\roman*),leftmargin=2.2em]
\item There is a unique normalized Koopman eigenfunctional $\psi$ on $\Basin$ with exponent $\lambda_\star$, and $\psi$ is of class $C^r$. Let $p$ be a real $C^r$ function near $u_\star$ in $\Sigma$ with $p(u_\star)=0$ and $Dp(u_\star)=q_\star$ on the tangent space of $\Sigma$, for instance the linear seed $p(u)=q_\star(u-u_\star)$. There is a neighborhood $\Sigma_0$ of $u_\star$ in $\Sigma$ with $P(\Sigma_0)\subset\Sigma_0$ on which the return iterates
\begin{equation}
    \chi_m\coloneqq\mu_\star^{-m}\,p\circ P^m
    \label{eq:section-laplace}
\end{equation}
converge to $\psi$ in $C^r$, with
\begin{equation}
    \|\chi_m-\psi\|_{C^k(\Sigma_0)}\le C_ka^m,\qquad 0\le k\le r,\ m\ge0 .
    \label{eq:laplace-rate}
\end{equation}
\item Let $\mathcal K\subset\Basin$ be compact and $\max\{\rho_f,a^2\}<\eta<a$. There is a constant $C$ such that
\begin{equation}
    \bigl\|\PhiFlow^t u - \gamma(t+\Theta(u))
       - e^{\lambda_\star t}\psi(u)\,v(t+\Theta(u))\bigr\|
       \le C\eta^{t/T}
    \label{eq:floquet-state-asymptotics}
\end{equation}
for all $u\in\mathcal K$ and $t\ge0$; if $\rho_f<a^2$, this also holds with $\eta=a^2$. If, in addition, $r\ge3$, $\mu_\star>0$ and $\rho_f<a^2$, the inhomogeneous variational equation
\begin{equation}
    \dot w=\bigl(\mathcal D\Delta+DF(\gamma(s))-2\lambda_\star\bigr)w+\tfrac12D^2F(\gamma(s))[v(s),v(s)]
    \label{eq:w-equation}
\end{equation}
has a unique $T$-periodic solution $w$, and for every $\eta_2$ with $\max\{\rho_f,a^3\}<\eta_2<a^2$, and also for $\eta_2=a^3$ if $\rho_f<a^3$,
\begin{equation}
    \PhiFlow^t u - \gamma(t+\Theta(u))
       - e^{\lambda_\star t}\psi(u)\,v(t+\Theta(u))
       - e^{2\lambda_\star t}\psi(u)^2\,w(t+\Theta(u))=O(\eta_2^{t/T})
    \label{eq:second-order-expansion}
\end{equation}
uniformly for $u\in\mathcal K$.
\item For $u_1,u_2\in\Basin$,
\[
    \|\PhiFlow^t u_1-\PhiFlow^t u_2\|=o(a^{t/T})\quad(t\to\infty)
    \qquad\Longleftrightarrow\qquad
    \Theta(u_1)=\Theta(u_2)\ \text{and}\ \psi(u_1)=\psi(u_2).
\]
In this case $\|\PhiFlow^t u_1-\PhiFlow^t u_2\|=O(\varrho^{t/T})$ for every $\varrho\in(\rho_f,a)$. If the phases are equal and the amplitudes differ, the distance decays exactly like $a^{t/T}$.
\end{enumerate}
\end{theorem}

The proofs are given in \cref{app:proofs}. Part~(i) shows that the amplitude assumed in phase--amplitude reduction exists on the whole basin and is fixed by its exponent and its normalization $D\psi(u_\star)=q_\star$. It also shows how to compute it. For a state $u\in\Basin$ the iteration is applied at the hit $\PhiFlow^\tau u$ of the isochron, where $\tau\equiv-\Theta(u)\pmod T$, and gives
\[
    \psi_m(u)\coloneqq e^{-\lambda_\star\tau}\mu_\star^{-m}p\bigl(\PhiFlow^{\tau+mT}u\bigr)=\psi(u)+O(a^m).
\]
This is the limit formula used for isostable coordinates in finite dimensions \cite{wilsonermentrout2018,wilson2019}. The rate $a^m$ cannot be improved for general seeds.

Part~(ii) makes the relation ``state $\approx$ orbit $+$ amplitude $\times$ Floquet mode'' precise on the whole basin. Let $R(t)$ denote the remainder, the expression inside the norm in \eqref{eq:floquet-state-asymptotics}. It has two sources. The faster transverse modes decay like $\varrho^{t/T}$ for every $\varrho>\rho_f$, and the quadratic terms of the equation produce a contribution of order $a^{2t/T}$. When $\rho_f<a^2$ the second one is the explicit term of \eqref{eq:second-order-expansion}, so that $\limsup_{t\to\infty}a^{-2t/T}\|R(t)\|=\psi(u)^2\max_s\|w(s)\|$, and the factor $a^2$ is attained whenever $\psi(u)\ne0$ and $w\not\equiv0$. Equation \eqref{eq:w-equation} is the reaction--diffusion form of the equation for the second-order coefficient in the formal expansion of \cite[Eq.~(17)]{wilson2020}; the expansion \eqref{eq:second-order-expansion} adds the remainder estimate.

Part~(iii) can be tested without any knowledge of Koopman operators. Two initial states prepared with equal phase and amplitude approach each other at least as fast as $\varrho^{t/T}$ for every $\varrho>\rho_f$, and in all examples below they do so at the rate $\rho_f$ of the second transverse mode. Within an isochron, the level sets of $\psi$ are therefore the classes of states whose solutions converge to each other faster than the slowest mode. This is the quantitative form of the statement that the joint level sets of phase and amplitude are the leaves of the fast foliation \cite{chenhaletan1997,buza2024ssm,eldering2018}.

The sensitivity functions of phase--amplitude reduction \cite{nakao2014,nakao2021phase,shirasaka2017} are the gradients of the phase and of the amplitude on the orbit, $Z(s)\coloneqq D\Theta(\gamma(s))$ and $q(s)\coloneqq D\psi(\gamma(s))$, which exist because $\Theta$ and $\psi$ are $C^r$. Differentiating \eqref{eq:phase-shift} and \eqref{eq:global-koopman-equation} at $\gamma(s)$ gives $Z(t)\mathcal V(t,s)=Z(s)$, $Z(s)[\dot\gamma(s)]=1$ and
\begin{equation}
    q(t)\mathcal{V}(t,s)=e^{\lambda_\star(t-s)}q(s)\quad(t\ge s),\qquad q(0)=q_\star,\qquad q(s)[v(s)]=1,
    \label{eq:adjoint-floquet}
\end{equation}
where the second relation is the normalization of $\psi$ and the third follows from the first two and \eqref{eq:floquet-vector}. Thus $q$ is the adjoint Floquet covector of $\mu_\star$. For $t>s$ the operator $\mathcal V(t,s)$ is bounded from $L^2(\Omega;\R^n)$ into the state space (\cref{app:setting}), so these relations extend $q(s)$ and $Z(s)$ to bounded linear functionals on $L^2$. These functionals are represented by square integrable functions of $x$, $q(s)[y]=\int_\Omega q(x,s)\cdot y(x)\dd x$ and likewise for $Z$. In \cite{nakao2021phase} the amplitude sensitivity is denoted by $I$, and the relations above are the integrated form of the adjoint equations given there.

\section{Models and numerical method}
\label{sec:models}

\subsection{Three classic models}

\begin{figure}[t]
\centering
\fig{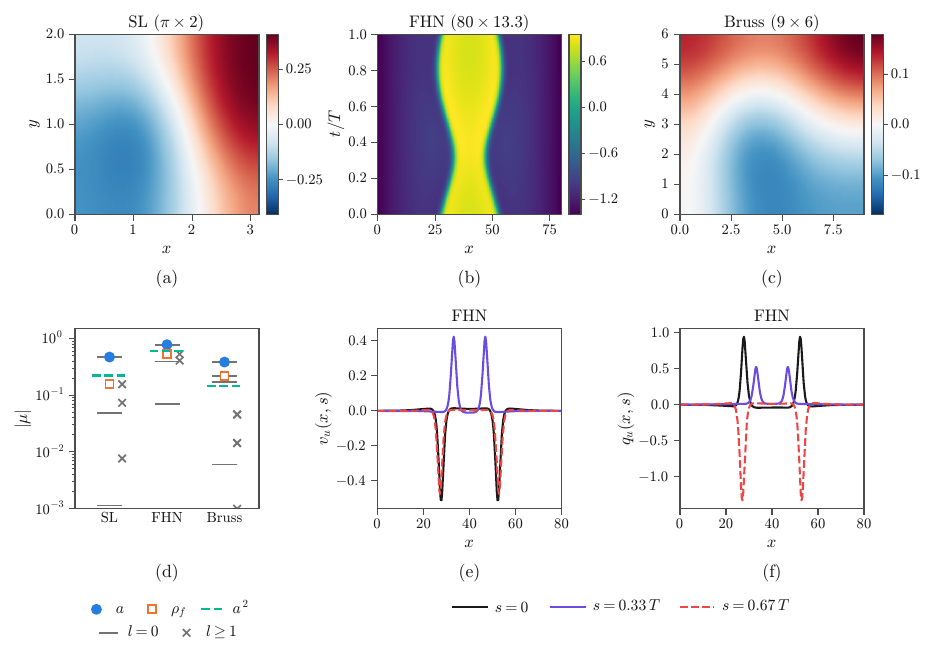}
\caption{The three examples. (a) Deviation of the local phase $\arg W$ from its spatial mean (color) in SL, for the farther initial state at $t=0$. (b) The oscillating stripe of FHN, $u(x,t)$ (color) over one period of the periodic orbit, which does not depend on $y$. (c) $u-\langle u\rangle$ (color) in Bruss ($9\times6$), for the farther initial state at $t=0$. (d) Moduli of the leading transverse multipliers, for modes that do not depend on $y$ ($l=0$, bars) and for modes that do ($l\ge1$, crosses), with the slowest multiplier $a$, $\rho_f$ and $a^2$ marked. SL and FHN have $\rho_f<a^2$, Bruss ($9\times6$) has $\rho_f>a^2$. (e,f) $u$ components of the Floquet vector $v(s)$ of the breathing mode of FHN and of its amplitude sensitivity $q(s)$, shown as a density in $x$, at three phases.}
\label{fig:examples}
\end{figure}

The three examples are posed on rectangles $\Omega=(0,L_x)\times(0,L_y)$. They are chosen so that the slowest transverse mode is of a different physical type in each, and so that both regimes $\rho_f<a^2$ and $\rho_f>a^2$ of \cref{thm:main}\,(ii) occur (\cref{tab:cases} and \cref{fig:examples}). None of the periodic orbits depends on $y$. The transverse spectrum therefore splits into blocks $\cos(l\pi y/L_y)$, $l\ge0$, and block $l$ is the linearization along the orbit as a function of $x$, with $\mathcal D\partial_{xx}$ replaced by $\mathcal D(\partial_{xx}-l^2\pi^2/L_y^2)$. We write $(k,l)$ for the mode $\cos(k\pi x/L_x)\cos(l\pi y/L_y)$ and $|\xi_{kl}|^2=(k\pi/L_x)^2+(l\pi/L_y)^2$. The aspect ratios are chosen so that in three of the four cases the second transverse mode varies along $y$; its rate $\rho_f$ then has no counterpart on an interval. The fields of the two-component models are called $u$ and $v$, as is customary; the subscripts in $v_u$, $q_u$ and $w_u$ denote the $u$ components of the Floquet vector $v(s)$, of the sensitivity $q(s)$ and of $w(s)$. The spatial mean over $\Omega$ is denoted by $\langle\cdot\rangle$ and is taken for each component.

\paragraph{Diffusive Stuart--Landau equation (SL).} The complex Ginzburg--Landau equation with real coefficients \cite{kuramoto1984,aransonkramer2002},
\begin{equation}
    \partial_t W=d\,\Delta W+(1-|W|^2)W+i\omega_0W,\qquad L_x=\pi,\quad L_y=2,\quad d=0.12,\quad \omega_0=1,
    \label{eq:sl}
\end{equation}
written for $(u,v)=(\operatorname{Re}W,\operatorname{Im}W)$, has the uniform periodic orbit $W=e^{i\omega_0t}$ with $T=2\pi$. In the co-rotating frame $\widetilde W=e^{-i\omega_0t}W$ the orbit is the equilibrium $\widetilde W\equiv1$, and the transverse exponents are $-d|\xi_{kl}|^2$ for the phase modes $i\cos(k\pi x/L_x)\cos(l\pi y/L_y)$, $(k,l)\ne(0,0)$, and $-2-d|\xi_{kl}|^2$ for the modulus modes. The slowest mode is the long-wave phase-diffusion mode $(1,0)$, with $\lambda_\star=-0.12$ and $\mu_\star=e^{-0.24\pi}$. The second is the phase mode $(0,1)$, which varies along $y$, with $\rho_f=a^{\pi^2/4}=a^{2.47}$; on the interval $(0,\pi)$ the second mode would be $(2,0)$, with $\rho_f=a^4$. The Floquet vector is $v(s)=ie^{i\omega_0s}\cos(\pi x/L_x)$. In the co-rotating frame, with $\lambda_\star=-d\pi^2/L_x^2$, the solution of \eqref{eq:w-equation} is real, time independent and independent of $y$,
\begin{equation}
    w=-\frac{1}{4(1+\lambda_\star)}-\frac{\cos(2\pi x/L_x)}{4(1+\lambda_\star+2d\pi^2/L_x^2)},
    \label{eq:sl-w}
\end{equation}
as follows from $\partial_tU=d\Delta U-2U-3U^2-V^2+\dots$ for $\widetilde W=1+U+iV$. All spectral data of this example are exact.

\paragraph{FitzHugh--Nagumo oscillating stripe (FHN).} The model of \cite{nakao2014,nakao2021phase},
\begin{equation}
    \partial_tu=u(u-\beta(x))(1-u)-v+\Delta u,\qquad
    \partial_tv=\epsilon(u-2v)+2.5\,\Delta v,
    \label{eq:fhn}
\end{equation}
with the heterogeneous excitability $\beta(x)=-1.1-0.5\,(2x/L_x-1)^2$ of \cite{nakao2014} and $L_x=80$, is a FitzHugh--Nagumo system \cite{fitzhugh1961,nagumo1962} that has an oscillating spot centered at $x=L_x/2$ on the interval $(0,L_x)$ \cite{nakao2014,nakao2021phase}. On the rectangle with $L_y=13.3$ the spot becomes a stripe parallel to the $y$ axis, and its periodic orbit is that of the interval. We use $\epsilon=0.0303$. The slowest transverse mode is the breathing mode of the stripe, in block $l=0$ and even under $x\mapsto L_x-x$. The second is the slowest mode of block $l=1$, a lateral undulation of the two fronts (\cref{sec:res-domain}), and $\rho_f<a^2$ (\cref{tab:cases}). The stripe is laterally unstable for $L_y\gtrsim14$ and is therefore stable only on narrow rectangles (\cref{sec:res-domain}). At the value $\epsilon=0.0295$ of \cite{nakao2021phase} we find $T=195.89$ on the interval, against the reported value $T\simeq196.5$; with the factor $(x/L-1/2)^2$ printed there in place of $(2x/L-1)^2$ we find $T=211.6$. At this value the two slowest transverse multipliers of block $l=0$ are $0.642$ and $-0.566$. We use the larger value of $\epsilon$ because the two slowest rates of this block are then well separated. The Floquet vector, which does not depend on $y$, is normalized to unit $L^2$ norm on the interval $(0,L_x)$, with $u>0$ at the center of the stripe.

\paragraph{Brusselator (Bruss).} The Brusselator, the standard two-variable model of an oscillating chemical reaction \cite{prigogine1968},
\begin{equation}
    \partial_tu=D_u\Delta u+A-(B+1)u+u^2v,\qquad
    \partial_tv=D_v\Delta v+Bu-u^2v,
    \label{eq:bruss}
\end{equation}
with $A=1$, $B=2.15$, $D_u=1$ and $D_v=2$, is slightly beyond the Hopf bifurcation of its uniform state at $B=1+A^2$ and below the Turing threshold $B=(1+A\sqrt{D_u/D_v})^2=2.91$. Its periodic orbit is spatially uniform and is the limit cycle of the kinetics. The transverse spectrum splits into the cosine modes $(k,l)$, whose multipliers depend only on $|\xi_{kl}|^2$. The mode $(0,0)$ carries the nontrivial multiplier of the kinetics (amplitude relaxation), and every other mode carries a phase-diffusion multiplier and a faster amplitude multiplier. On the rectangle $9\times6$ the slowest mode is the uniform amplitude mode, and $\rho_f$ belongs to the phase-diffusion mode $(1,0)$; since $\rho_f>a^2$ (\cref{tab:cases}), Bruss is the example of this regime. The exponent of the phase-diffusion mode is $1.25$ times the long-wave value $-\alpha_{\mathrm K}|\xi_{10}|^2$ of Kuramoto's phase diffusion equation, $\alpha_{\mathrm K}=1.5760$ \cite{kuramoto1984}. On larger rectangles a phase-diffusion mode is the slowest one, as in SL; this situation is examined in \cref{sec:res-domain} on the rectangle $20\times13$, where $\rho_f$ belongs to the phase-diffusion mode $(0,1)$ along $y$. We call the two examples Bruss ($9\times6$) and Bruss ($20\times13$); Bruss without a size stands for Bruss ($9\times6$). The Floquet vector is normalized to unit $L^2$ norm on the interval $(0,L_x)$, with positive mean of $u$, in Bruss ($9\times6$), and so that the first cosine coefficient of $v_u(0)$ equals one in Bruss ($20\times13$).

\begin{table}[t]
\centering
\footnotesize
\setlength{\tabcolsep}{2.6pt}
\begin{tabular}{@{}lrrrrrrcll@{}}
\toprule
Example & grid & $K$ & $T$ & $a$ & $a^2$ & $\mu_3$ & regime & slowest mode & second \\
\midrule
SL ($\pi\times 2$) & $65\times33$ & 600 & 6.2832 & 0.4705 & 0.2214 & $+0.1556$ & $a^2$ & phase diffusion, $(1,0)$ & $(0,1)$ \\
FHN ($80\times 13.3$) & $257\times33$ & 2000 & 193.1057 & 0.7769 & 0.6036 & $+0.5289$ & $a^2$ & breathing of the stripe & $l=1$ \\
Bruss ($9\times 6$) & $65\times33$ & 800 & 6.3447 & 0.3833 & 0.1469 & $+0.2184$ & $\rho_f$ & amplitude relaxation, $(0,0)$ & $(1,0)$ \\
Bruss ($20\times 13$) & $65\times41$ & 800 & 6.3447 & 0.7763 & 0.6027 & $+0.5356$ & $a^2$ & phase diffusion, $(1,0)$ & $(0,1)$ \\
\bottomrule
\end{tabular}
\caption{The examples, for the models \eqref{eq:sl} (SL), \eqref{eq:fhn} (FHN) and \eqref{eq:bruss} (Bruss), with the size $L_x\times L_y$ of the rectangle. The columns give the grid of $(N_x+1)\times(N_y+1)$ points, the number $K$ of time steps per period, the period $T$, the slowest multiplier $a=\mu_\star$, $a^2$, the next transverse multiplier $\mu_3$ (in the order $\mu_1=1$, $\mu_2=\mu_\star$, $|\mu_3|=\rho_f$), the regime of the remainder of \cref{thm:main}\,(ii), and the slowest and the second transverse mode, labeled by $(k,l)$ or by the block $l$. Bruss ($20\times13$) is examined in \cref{sec:res-domain}.}
\label{tab:cases}

\end{table}

\subsection{Discretization and fitting}
\label{sec:discretization}

Space is discretized by a cosine pseudospectral method on $(N_x+1)\times(N_y+1)$ equispaced points including the boundary, which satisfies the Neumann conditions exactly. Time is discretized by the fourth-order exponential time-differencing Runge--Kutta scheme ETDRK4 \cite{coxmatthews2002,kassamtrefethen2005} with $K$ steps per period. The first and the second derivative of the discrete step map are computed exactly, by differentiating its stages. The periodic orbit and its period are obtained by Newton shooting. Since the orbit does not depend on $y$, it is computed on the interval, and the discrete monodromy matrix is block diagonal in the cosine modes $\cos(l\pi y/L_y)$. The multipliers are the eigenvalues of the blocks $l\le3$, and for the uniform orbits of SL and Bruss those of the $2\times2$ blocks of the modes $(k,l)$. The Floquet vector $v(s)$ is propagated along the orbit by the step Jacobians, and the covectors $q(s)$ and $Z(s)$ by their transposes; no backward evolution of the nonlinear equation is used. The second-order term $w$ is the periodic solution of the discrete analogue of \eqref{eq:w-equation}. The periodic orbit and its Floquet data are therefore exact for the discrete flow up to rounding, and they satisfy the Floquet and adjoint relations with the full two-dimensional step map to $5\times10^{-15}$. All initial states depend on $x$ and $y$ and are evolved by the two-dimensional scheme, so the tests of \cref{sec:results} compare quantities of one and the same discrete system. Details are given in \cref{app:numerics}.

All computations use double precision. The estimators of the amplitude multiply small differences by $a^{-m}$ or $e^{-\lambda_\star t}$, so amplified rounding and discretization errors set a numerical floor to their accuracy. The rounding errors accumulate over $K$ steps per period, so that this floor is higher in FHN, with its long period and $N_x=256$, than in SL and Bruss. A decay factor is the exponential of the least-squares slope of $\log e_n$ against $n$, where $e_n$ is an error, a successive difference or a norm, and $n$ counts returns or periods. The floor $e_{\mathrm{fl}}$ of a sequence is estimated from its last quarter. The fit window is chosen by a fixed rule, the same for all sequences. It consists of the entries with $n\ge2$ that lie between $30\,e_{\mathrm{fl}}$ and $30\cdot10^{2.5}\,e_{\mathrm{fl}}$ before the floor is reached, and it contains at least three points. The distance of two solutions with different amplitudes (\cref{sec:res-corollary}), which reaches no floor within the computed time, is fitted over its last two and a half decades. The discretization errors with respect to the partial differential equation are reported in \cref{sec:accuracy,app:resolution}.

\subsection{Initial states and probe sections}
\label{sec:states}

For each example we use four initial states, called near, moderate, farther and far, at increasing distance from the orbit. The first three are $\gamma(s_0)+\delta u$ with $s_0/T=0.1$, $0.45$ and $0.8$ and $\delta u=A\,(P_1,0.6P_2)\pm0.6A\,v(s_0)/\max|v(s_0)|$. Here $P_1$ and $P_2$ are fixed random combinations of the cosine modes $(k,l)$, $k\le3$, $l\le2$, with maximum one, and the sign is the one for which $q(s_0)\delta u>0$, so that no amplitude is accidentally small. In FHN the combinations extend over $k\le8$, and their modes with $l\ge1$ are reduced by the factor $0.2$. The sizes are $A=0.05$, $0.2$, $0.4$ in SL (for $\operatorname{Re}W$ and $\operatorname{Im}W$), $0.1$, $0.15$, $0.3$ in FHN and $0.05$, $0.15$, $0.3$ in Bruss. The far state is a crude initial profile. In SL it is a state of modulus below $0.6$, close to the unstable state $W=0$ in part of the domain. In FHN it is the box-shaped stripe used to find the orbit, with a small multiple of $\cos(\pi y/L_y)$ added, and in Bruss a perturbation of the unstable uniform steady state. All states satisfy the Neumann conditions, and apart from the far state of FHN, which is even in $x$, none of them has a reflection or conjugation symmetry. Their phases and amplitudes are listed in \cref{tab:states}.

\begin{table}[t]
\centering
\footnotesize
\setlength{\tabcolsep}{3.2pt}
\begin{tabular}{@{}lrrrrrrrr@{}}
\toprule
 & \multicolumn{2}{c}{near} & \multicolumn{2}{c}{moderate} & \multicolumn{2}{c}{farther} & \multicolumn{2}{c}{far}\\
\cmidrule(lr){2-3}\cmidrule(lr){4-5}\cmidrule(lr){6-7}\cmidrule(lr){8-9}
 & $\Theta/T$ & $\psi$ & $\Theta/T$ & $\psi$ & $\Theta/T$ & $\psi$ & $\Theta/T$ & $\psi$\\
\midrule
SL ($\pi\times 2$) & 0.0989 & $-0.0405244$ & 0.4558 & $-0.144525$ & 0.8298 & $-0.279245$ & 0.1230 & $-1.09749$ \\
FHN ($80\times 13.3$) & 0.0548 & $+9.0454$ & 0.4810 & $-1.7938$ & 0.9821 & $-1.1409$ & 0.2840 & $-2.1441$ \\
Bruss ($9\times 6$) & 0.1015 & $+0.131167$ & 0.4358 & $-0.405643$ & 0.9503 & $+0.844828$ & 0.1580 & $+33.9501$ \\
\bottomrule
\end{tabular}
\caption{Phases $\Theta/T$ and amplitudes $\psi$ of the four initial states, for the normalizations of $v(0)$ stated in \cref{sec:models} (in SL, unit first cosine coefficient of $\operatorname{Im}(e^{-i\omega_0s}v)$). The FHN amplitudes are given to five digits; their last digit is uncertain because of the discretization error (\cref{app:resolution}).}
\label{tab:states}

\end{table}

The tests of \cref{sec:res-phase,sec:res-section} use a \emph{transverse section} through $u_\star$, a set $\mathcal S=\{u:\ell(u-u_\star)=0\}$, where $\ell$ is a continuous linear functional with $\ell(\dot\gamma(0))>0$. Since point values are continuous functionals on the state space, the threshold crossing of a local signal, $\ell(u)=u_j(x_0)$ for one component $u_j$ at one point $x_0$, is admissible whenever $\partial_t\gamma_j(x_0,0)\ne0$. We call it a \emph{probe section}. It is the way the phase of an oscillation is measured in experiments. In the examples the probe section is the threshold crossing of $\operatorname{Im}W$ (SL) and of $u$ (Bruss) at the grid point nearest to $(0.3L_x,0.3L_y)$, and of $u$ at $(x_0,y_0)=(27.81,4.16)$ (FHN), where $x_0$ is the steepest point of the left front at phase zero.

\section{Numerical results}
\label{sec:results}

Each subsection first names the part of \cref{thm:main} that it tests on the three examples. Where a test uses a formula that follows from the theorem, the formula is derived there. \Cref{sec:res-domain} repeats the tests for the Brusselator on a larger rectangle and examines the lateral stability of the FHN stripe. \Cref{tab:rates} collects the predicted and the fitted decay factors per period, and \cref{tab:accuracy} the accuracy of the constructions. The tests are labeled E2--E8 as in the published notebooks, and E3S is the variant of E3 on a transverse section (\cref{sec:res-section}). The figures show the error curves from which the factors are obtained.

\begin{table}[t]
\centering
\footnotesize
\setlength{\tabcolsep}{4pt}
\begin{tabular}{@{}l>{\raggedright\arraybackslash}p{33mm}lcccc@{}}
\toprule
Test & Quantity & Predicted & SL & FHN & Bruss ($9\times6$) & Bruss ($20\times13$) \\
\midrule
E2 & phase from probe crossings, \eqref{eq:phase-returns} & $a$ & \makecell{0.4705\\(0.4705)} & \makecell{0.7769--0.7770\\(0.7769)} & \makecell{0.3814--0.3844\\(0.3833)} & \makecell{0.7763--0.7764\\(0.7763)} \\
E2 & phase from the linear isochron, \eqref{eq:phase-lin} & $a^2$ & \makecell{0.01067--0.01201\\(0.01085)$^\ast$} & \makecell{0.6012--0.6024\\(0.6036)} & \makecell{0.1443--0.1494\\(0.1469)} & \makecell{0.5257--0.6050\\(0.6027)} \\
E3 & return iteration \eqref{eq:section-laplace}, quadratic seed & $a$ & \makecell{0.4705\\(0.4705)} & \makecell{0.7746--0.8433\\(0.7769)} & \makecell{0.3829--0.3847\\(0.3833)} & \makecell{0.7763--0.7764\\(0.7763)} \\
E3 & return iteration, linear seed & $a$ & \makecell{0.2213--0.2214\\(0.2214)$^\ast$} & \makecell{0.7747--0.7882\\(0.7769)} & \makecell{0.3831--0.3851\\(0.3833)} & \makecell{0.5761--0.6051\\(0.6027)$^\ast$} \\
E3S & amplitude from return times, \eqref{eq:any-section} & $a$ & \makecell{0.2211--0.2214\\(0.2214)$^\ast$} & \makecell{0.7446--0.8081\\(0.7769)} & \makecell{0.3807--0.3867\\(0.3833)} & \makecell{0.7760--0.7763\\(0.7763)} \\
E6 & deviation from the orbit & $a$ & \makecell{0.4705\\(0.4705)} & \makecell{0.7763--0.7794\\(0.7769)} & \makecell{0.3832--0.3833\\(0.3833)} & \makecell{0.7763\\(0.7763)} \\
E6 & remainder after the leading term, \eqref{eq:floquet-state-asymptotics} & $\max\{\rho_f,a^2\}$ & \makecell{0.1861--0.2214\\(0.2214)} & \makecell{0.6024--0.6033\\(0.6036)} & \makecell{0.2155--0.2206\\(0.2184)} & \makecell{0.5939--0.6007\\(0.6027)} \\
E6 & remainder after the second-order term, \eqref{eq:second-order-expansion} & $\max\{\rho_f,a^3\}$ & \makecell{0.1556\\(0.1556)} & \makecell{0.5122--0.5296\\(0.5289)} & -- & \makecell{0.5360--0.5377\\(0.5356)} \\
E7 & distance, equal phase and amplitude & $\rho_f$ & \makecell{0.1556\\(0.1556)} & \makecell{0.5263\\(0.5289)} & \makecell{0.2200\\(0.2184)} & \makecell{0.5356\\(0.5356)} \\
E7 & distance, equal phase, different amplitude & $a$ & \makecell{0.4705\\(0.4705)} & \makecell{0.7758\\(0.7769)} & \makecell{0.3838\\(0.3833)} & \makecell{0.7762\\(0.7763)} \\
\bottomrule
\end{tabular}
\caption{Predicted and fitted decay factors per period. Each entry gives the range of the fitted factor over the four initial states and, in brackets, the predicted value computed from the multipliers; a single value means that the four agree to the digits shown, and E7 uses one pair of states. Fits are taken over the geometric range above the numerical floor (\cref{sec:discretization}). $^\ast$Symmetries improve on the general rate (\cref{app:symmetry}). The predicted values are then $a^6$ in SL for the linear isochron (three states, since the error of the near state reaches the floor after one period), and $a^2$ for the odd linear seeds of SL and Bruss ($20\times13$) and for the return times in SL. The row of the second-order term applies only when $\rho_f<a^2$, and -- marks the other cases; for FHN its entry is fitted for the laterally excited states of \cref{sec:res-domain}. Deviations beyond $5\%$ are discussed in \cref{sec:res-phase,sec:res-amplitude,sec:res-expansion,sec:res-second,sec:res-domain}.}
\label{tab:rates}

\end{table}

\subsection{Periodic orbits and Floquet spectra}
\label{sec:spectra}

This subsection checks the periodic orbits and the Floquet data on which \cref{ass:transverse-stability} and all predictions rest. \Cref{fig:examples}(a--c) shows a phase pattern of SL, the oscillating stripe of FHN and a nonuniform state of the Brusselator. The leading multipliers are shown in \cref{fig:examples}(d). In SL the computed multipliers agree with the exact ones to $1.4\times10^{-11}$, the period to $6\times10^{-10}$, and the computed second-order profile $w(0)$ with \eqref{eq:sl-w} to $6.5\times10^{-10}$; these errors decrease by the factor $16$ when $K$ is doubled. In the Brusselator each multiplier belongs to one cosine mode $(k,l)$, and the multipliers agree to $3\times10^{-11}$ with those of the mode-wise linearized kinetics, computed independently with an adaptive eighth-order Runge--Kutta method. In all examples the computed periodic orbit closes to $10^{-12}$ or better, $v$, $q$, $Z$ and $w$ are periodic to $2\times10^{-13}$, and the duality $q(s)[v(s)]=1$ holds to $3\times10^{-14}$. \Cref{fig:examples}(e,f) shows the Floquet vector and the amplitude sensitivity of the breathing mode of the FHN stripe, which do not depend on $y$. Their $u$ components are concentrated at the two fronts ($u>0.5$ on $28.8<x<51.3$ at $s=0$ and on $34.1<x<45.9$ at $s=T/3$), so that in the activator the breathing mode is a symmetric displacement of the two fronts.

\subsection{Asymptotic phase}
\label{sec:res-phase}

This subsection tests \cref{thm:main}\,(ii) through two estimates of the phase (E2). Let $u\in\Basin$, and let $s_0<s_1<s_2<\dots$ be the successive times at which $\PhiFlow^tu$ crosses a transverse section $\mathcal S$ (\cref{sec:states}) near $u_\star$ in the direction of the flow, eventually once per period. The state at the $n$th crossing lies on $\mathcal S$ and, by \eqref{eq:floquet-state-asymptotics}, within $O(a^n)$ of $\gamma(s_n+\Theta(u))$. Since the orbit crosses $\mathcal S$ transversally at $\gamma(0)=u_\star$, the time $s_n+\Theta(u)$ differs from a multiple of $T$ by $O(a^n)$, that is,
\begin{equation}
    \Theta(u)=-s_n+O(a^n)\pmod T .
    \label{eq:phase-returns}
\end{equation}
The second estimate uses the phase sensitivity $Z$. Since $Z(s)[\dot\gamma(s)]=1$, the equation $Z(s)[\tilde u-\gamma(s)]=0$ has, for a state $\tilde u$ close to $\Gam$, a unique solution $s=\theta_{\mathrm{lin}}(\tilde u)$ near $\Theta(\tilde u)$ modulo $T$. It is the phase of the point of the orbit whose linear isochron, the hyperplane tangent to its isochron, contains $\tilde u$. Since $\Theta$ is $C^2$, Taylor's formula at this point gives $\Theta(\tilde u)=\theta_{\mathrm{lin}}(\tilde u)+O(\|\tilde u-\gamma(\Theta(\tilde u))\|^2)$. The state $\PhiFlow^{nT}u$ has the phase $\Theta(u)$ and, by \eqref{eq:floquet-state-asymptotics}, the distance $O(a^n)$ from $\gamma(\Theta(u))$. Hence
\begin{equation}
    \Theta(u)=\theta_{\mathrm{lin}}(\PhiFlow^{nT}u)+O(a^{2n})\pmod T .
    \label{eq:phase-lin}
\end{equation}
Here and below the constants in the error terms depend on $u$.

\begin{figure}[t]
\centering
\fig{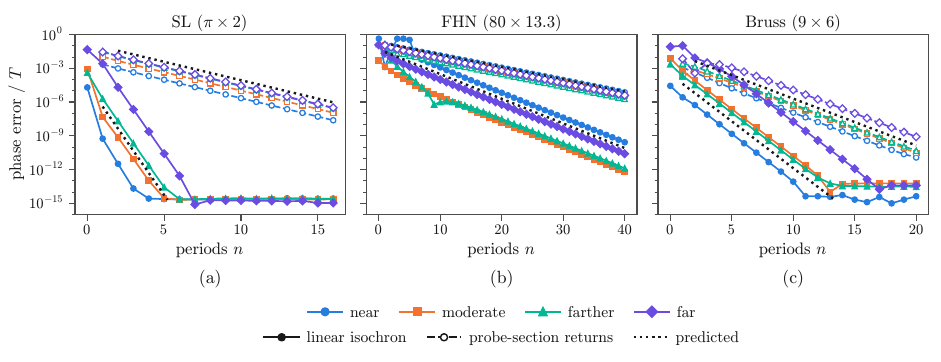}
\caption{Phase estimators (E2). Error of the phase, in units of $T$, after $n$ periods, for the four initial states, obtained from the crossing times of the probe section (open markers, \eqref{eq:phase-returns}) and from the linear isochron $\theta_{\mathrm{lin}}(\PhiFlow^{nT}u)$ (filled markers, \eqref{eq:phase-lin}). The dotted lines show the predicted factors $a^n$ and $a^{2n}$ ($a^{6n}$ for SL, see the text).}
\label{fig:phase}
\end{figure}

\Cref{fig:phase} shows the errors of the two estimates, measured against a reference phase given by \eqref{eq:phase-lin} with $n$ so large that its error is below $10^{-14}T$. The phase obtained from the crossing times of the probe section converges at the factor $a$ in every example, and the linear-isochron phase converges at $a^2$ in FHN and Bruss (\cref{tab:rates}). In Bruss ($9\times6$), where $a=0.38$, the fit window of two and a half decades (\cref{sec:discretization}) contains only six returns for the crossing-time phase and three for the linear-isochron phase, and the fitted factors scatter by up to $0.8\%$ and $1.8\%$. In SL the linear-isochron phase converges faster, at $a^6$. This is a consequence of the symmetries of the model. The linear-isochron phase of SL is the phase of the spatial mean $\langle W\rangle$. By the reflections $x\mapsto L_x-x$ and $y\mapsto L_y-y$ and complex conjugation in the co-rotating frame, its error has no term that is quadratic in the slowest mode alone and no low-order term that contains the mode $(0,1)$. The leading terms are of the order of the square of the slowest mode times the phase mode $(2,0)$ (\cref{app:symmetry}). Its error reaches the rounding level after three or four periods, so these fits use three points, and the factor of the moderate state, $0.0120$, is still $11\%$ above $a^6$; its successive ratios decrease from $0.015$ to $0.012$. The estimate \eqref{eq:phase-lin} is only an upper bound. In SL and Bruss the linear-isochron phase reaches the rounding level, below $10^{-13}T$.

\subsection{Return iteration, Koopman relation and sensitivity of the amplitude}
\label{sec:res-amplitude}

\begin{figure}[t]
\centering
\fig{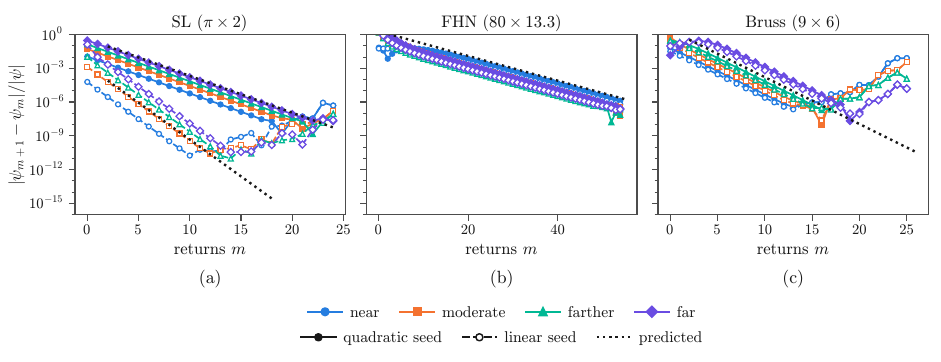}
\caption{Return iteration on the isochron (E3). Cauchy differences $|\psi_{m+1}-\psi_m|/|\psi|$ for the quadratic seed (filled markers) and the linear seed (open markers). The dotted lines show $a^m$, and $a^{2m}$ for the linear seed of SL, whose slowest mode is odd under $x\mapsto L_x-x$. The curves level off or turn up at the amplified rounding level.}
\label{fig:amplitude}
\end{figure}

This subsection tests \cref{thm:main}\,(i) by the return iteration (E3), by the Koopman relation (E4) and by the gradient of $\psi$ on the orbit, which satisfies \eqref{eq:adjoint-floquet} (E5). \Cref{fig:amplitude} shows the convergence of the return iteration \eqref{eq:section-laplace}, measured by the Cauchy differences $|\psi_{m+1}-\psi_m|/|\psi|$. For the quadratic seed $p=c+\kappa c^2$, $c=q_\star(u-u_\star)$, which is generic, the fitted factor is $a$ in all three examples. We take $\kappa=1$, except in Bruss ($9\times6$), where $\psi=c+0.99c^2+\dots$ along the slow direction, so that $\kappa=1$ would give an almost exact seed and hide the generic rate; there we take $\kappa=-1$. For the linear seed it is again $a$ in FHN and Bruss, and it is $a^2$ in SL (\cref{tab:rates}). In SL the periodic orbit is uniform, the slowest mode $\cos(\pi x/L_x)$ is odd under the reflection $x\mapsto L_x-x$, and so is the linear seed, while $\rho_f<a^2$. This is a symmetry acceleration (\cref{app:symmetry}). The breathing mode of the stripe and the amplitude mode of the Brusselator are even, and no acceleration occurs. In FHN the near state, whose amplitude $\psi=9.0$ is the largest of the four, is not yet in the asymptotic regime over the fit window, and its factors are $0.788$ (linear seed) and $0.843$ (quadratic seed). For $m=29$--$45$ the ratios of its successive differences lie between $0.776$ and $0.778$ for both seeds.

The iteration stops improving when rounding errors, amplified by $\mu_\star^{-m}$, reach the size of the truncation error. For the linear seed the smallest Cauchy differences are $10^{-11}$--$4\times10^{-11}$ in SL, $10^{-7}$--$6\times10^{-7}$ in FHN and $2\times10^{-8}$--$2\times10^{-7}$ in Bruss. As reference value of $\psi$ we remove the leading geometric term of the sequence and take the result where it varies least (\cref{app:reference}). The linear and the quadratic seed, whose truncation errors differ, then give the same value of $\psi$ to the accuracy listed in \cref{tab:accuracy}. The Koopman relation $e^{-\lambda_\star s}\psi(\PhiFlow^su)=\psi(u)$, evaluated with independent computations for the moderate and the farther state at the shifts $s=0.37T$, $1.5T$ and $2.8T$, holds to the accuracy listed there (E4). We compute the gradient of $\psi$ on the orbit at $s=0$, $T/3$ and $2T/3$ by centered finite differences of the full construction, with the step $10^{-4}$ ($10^{-3}$ in FHN), in the directions of $v(s)$, of $\dot\gamma(s)$ and of two smooth perturbations. It agrees with the adjoint covector $q(s)$ to the accuracy of the finite differences (E5). In particular, the derivative along the orbit vanishes, as it must because $\psi$ vanishes on $\Gam$, and the derivative along $v(s)$ equals one, as required by \eqref{eq:adjoint-floquet}.

\subsection{Amplitude from actual return times}
\label{sec:res-section}

\begin{figure}[t]
\centering
\fig{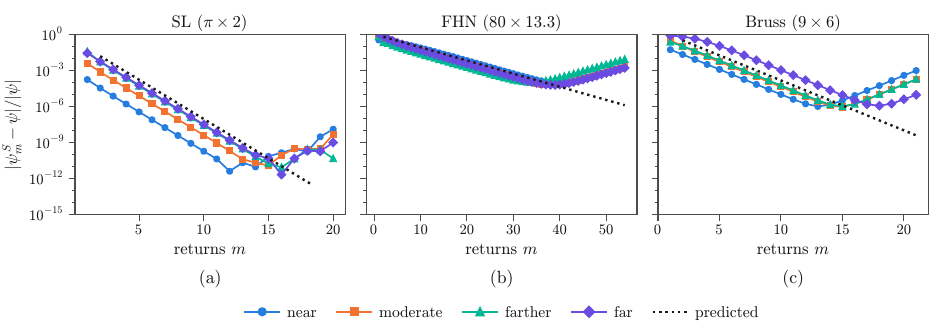}
\caption{Amplitude from the actual crossing times of the probe section (E3S). Relative error of formula \eqref{eq:any-section} after $m$ crossings for the four initial states. The dotted line shows $a^m$ ($a^{2m}$ for SL). The error grows again when the discretization offset of the crossing states, amplified by $a^{-m}$, dominates.}
\label{fig:section}
\end{figure}

This subsection tests \cref{thm:main}\,(i) with a transverse section and the actual return times in place of the isochron and the period (E3S, \cref{fig:section}). By \eqref{eq:global-koopman-equation}, $\psi(u)=e^{-\lambda_\star s_m}\psi(\PhiFlow^{s_m}u)$ at the crossing times of \cref{sec:res-phase}. Let $p_{\mathcal S}$ be a $C^2$ function on $\mathcal S$ near $u_\star$ with $p_{\mathcal S}(u_\star)=0$ whose differential at $u_\star$ is $q_\star$ on the tangent space of $\mathcal S$, for instance the linear seed $p_{\mathcal S}(\tilde u)=q_\star(\tilde u-u_\star)$. Within $\mathcal S$ the difference $\psi-p_{\mathcal S}$ vanishes at $u_\star$ together with its differential, because $D\psi(u_\star)=q_\star$, and by \eqref{eq:floquet-state-asymptotics} and \eqref{eq:phase-returns} the crossing states approach $u_\star$ like $a^m$. Replacing $\psi$ by $p_{\mathcal S}$ at the $m$th crossing therefore costs $O(a^{2m})$, which is multiplied by $|e^{-\lambda_\star s_m}|=O(a^{-m})$. Hence
\begin{equation}
    \psi(u)=e^{-\lambda_\star s_m}\,p_{\mathcal S}\bigl(\PhiFlow^{s_m}u\bigr)+O(a^m).
    \label{eq:any-section}
\end{equation}
This estimate needs neither the phase nor the isochron. It differs from the isochron construction of \cite{wilsonermentrout2018} in that it uses the measured return times; the related question of how the choice of a Poincar\'e section affects phase estimates is studied in \cite{arai2024}.

With the probe section and the linear seed, the error decays at the factor $a$ in FHN and Bruss (\cref{tab:rates}). In FHN the fitted factors scatter by up to $4\%$ about $a$. The next term of the error is smaller only by a factor of order $a^m$, which dies out slowly for $a=0.78$, so the fit window is not yet asymptotic. For $m=18$--$28$ the ratio of successive errors lies between $0.775$ and $0.780$ for three states and between $0.776$ and $0.791$ for the farther state, before the offset described below takes over. In SL it decays at $a^2$, faster than the general bound, again because of the symmetries of the model, here the reflections together with the rotations $W\mapsto e^{i\phi}W$ (\cref{app:symmetry}). In Bruss ($20\times13$), which has the reflections but no rotation symmetry, the general rate $a$ is observed (\cref{sec:res-domain}).

The error curves are U-shaped. The crossing states of the discrete flow converge to a point that differs from $u_\star$ by a small offset, of the size of the local error of the partial step by which a crossing state is computed. The slow component of this offset is amplified by $e^{-\lambda_\star s_m}\approx a^{-m}$. A fit of the FHN error curves to $Ca^m+\delta a^{-m}$ gives $C=0.3$--$0.9$ and $\delta=2\times10^{-9}$--$10^{-8}$, and it reproduces the observed minima, $6\times10^{-5}$--$1.1\times10^{-4}$ at $m=34$--$40$. The best accuracies of the other examples are $2\times10^{-12}$--$1.2\times10^{-11}$ (SL) and $9\times10^{-7}$--$1.2\times10^{-6}$ (Bruss). The same mechanism applies to measured data, where the offset is a systematic error of the detected state (\cref{sec:interpretation}).

\subsection{Leading Floquet term}
\label{sec:res-expansion}

\begin{figure}[t]
\centering
\fig{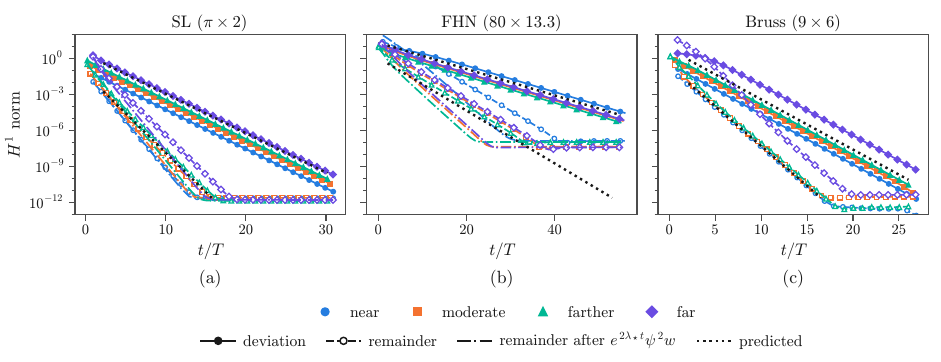}
\caption{Floquet expansion (E6). $H^1$ norms for the four initial states, sampled once per period at the times with $t+\Theta(u)\in T\Z$, from which the factors are fitted. Shown are the deviation $\PhiFlow^tu-\gamma(t+\Theta(u))$ (solid, filled markers), the remainder after the leading Floquet term (dashed, open markers) and, for $\rho_f<a^2$, the remainder after the second-order term $e^{2\lambda_\star t}\psi^2w$ (dash-dotted). The dotted black lines show $a^{t/T}$ and $\max\{\rho_f,a^2\}^{t/T}$. The FHN curves are for the initial states of \cref{sec:models}, whose second remainder decays at $a^3$ (\cref{sec:res-domain}).}
\label{fig:expansion}
\end{figure}

This subsection tests the Floquet expansion \eqref{eq:floquet-state-asymptotics} of \cref{thm:main}\,(ii), directly and through its inversion for the amplitude (E6). \Cref{fig:expansion} shows the $H^1$ norms of the deviation $\PhiFlow^tu-\gamma(t+\Theta(u))$ and of the remainder after subtraction of the leading Floquet term $e^{\lambda_\star t}\psi(u)v(t+\Theta(u))$. The deviation decays at the factor $a$, and the remainder at $\max\{\rho_f,a^2\}$ in both regimes (\cref{tab:rates}). For $\rho_f<a^2$, in SL and FHN, the remainder is the second-order term of \cref{sec:res-second}. For $\rho_f>a^2$, in the Brusselator, it is the second transverse mode, here the phase-diffusion mode $(1,0)$. The exception is the near state of SL, whose amplitude is small, $\psi=-0.04$. Over the fit window its remainder is dominated by the phase mode $(0,1)$, which decays relative to the second-order term only by $\rho_f/a^2=0.70$ per period, and its factor, $0.186$, lies between $\rho_f$ and $a^2$.

\begin{figure}[t]
\centering
\fig{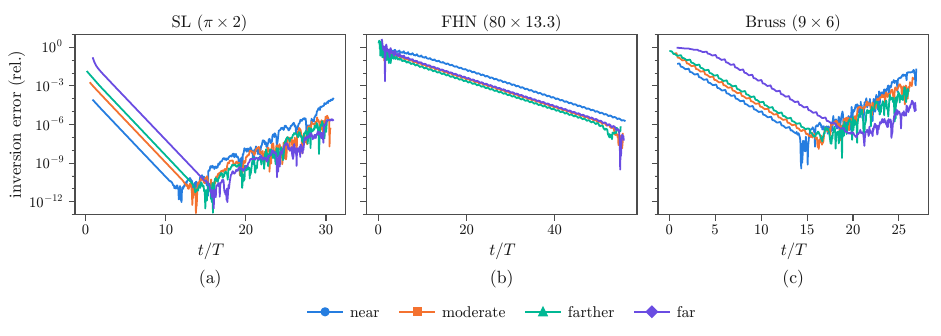}
\caption{Inversion formula \eqref{eq:adjoint-amplitude-limit}. Relative error of $e^{-\lambda_\star t}q(t+\Theta)[\PhiFlow^tu-\gamma(t+\Theta)]$ as an estimate of $\psi(u)$. The error decreases at the factor $\max\{\rho_f,a^2\}/a$ and then grows with the amplified rounding error; the sharp dips are sign changes of the error.}
\label{fig:inversion}
\end{figure}

The expansion can be solved for the amplitude. Applying $q(t+\Theta(u))$ to the difference estimated in \eqref{eq:floquet-state-asymptotics} and using $q(s)[v(s)]=1$ gives, with $\eta$ as in \cref{thm:main}\,(ii),
\begin{equation}
    \psi(u)=e^{-\lambda_\star t}q(t+\Theta(u))\bigl[\PhiFlow^t u-\gamma(t+\Theta(u))\bigr]+O\bigl((\eta/a)^{t/T}\bigr).
    \label{eq:adjoint-amplitude-limit}
\end{equation}
This inversion formula recovers $\psi$ from a single snapshot of the solution, its phase and the adjoint covector (\cref{fig:inversion}). Its error decreases at the factor $\max\{\rho_f,a^2\}/a$ until the amplified rounding error dominates. \Cref{tab:accuracy} lists the best relative accuracy for the least favorable initial state.

\subsection{Second-order term and mean-field observables}
\label{sec:res-second}

\begin{figure}[t]
\centering
\fig{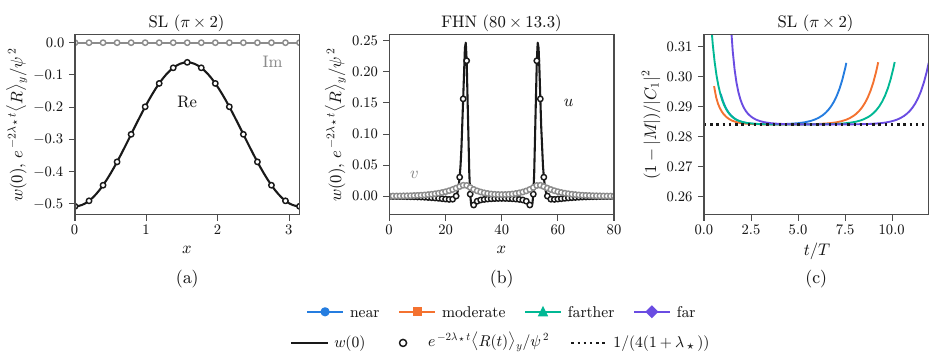}
\caption{Second-order term (E6, E8). (a,b) Profile $w(0)$ from \eqref{eq:w-equation} (lines) and mean over $y$ of the scaled remainder, $e^{-2\lambda_\star t}\langle R(t)\rangle_y/\psi^2$, of the farther state at the time of best agreement (markers), for SL (real and imaginary parts in the co-rotating frame, black and gray) and FHN (components $u$ and $v$, black and gray). (c) Phase-free ratio \eqref{eq:sl-ratio} in SL for the four initial states, with the limit $1/(4(1+\lambda_\star))$ as dotted line. The curves are shown until amplified rounding errors dominate.}
\label{fig:second-order}
\end{figure}

This subsection tests the second-order expansion \eqref{eq:second-order-expansion} of \cref{thm:main}\,(ii), directly (E6) and through the mean field (E8). For $\rho_f<a^2$, \eqref{eq:second-order-expansion} predicts that the remainder $R(t)$ of \eqref{eq:floquet-state-asymptotics}, scaled as $e^{-2\lambda_\star t}R(t)/\psi(u)^2$, converges to the profile $w(t+\Theta(u))$, the same for all initial states. Here $w$ does not depend on $y$, while the second transverse mode of SL and FHN varies along $y$ and has zero mean in $y$. We therefore compare $w$ with the mean $\langle\cdot\rangle_y$ over $y$ of the scaled remainder, which removes this mode (\cref{fig:second-order}(a,b), at phase zero). The best relative $H^1$ differences are $8\times10^{-5}$--$10^{-4}$ in SL and $7\times10^{-4}$--$1.7\times10^{-3}$ in FHN; the approach is limited by the next term and by the amplification $e^{-2\lambda_\star t}$ of rounding errors. Without the mean over $y$ the approach is slow in SL, whose initial states excite the mode $(0,1)$ strongly. This part of the remainder decays relative to the second-order term only by $\rho_f/a^2=0.70$ per period, as stated by \eqref{eq:second-order-expansion}, and the best differences are $10^{-2}$--$7\times10^{-2}$ ($0.4$ for the near state). After subtraction of the second-order term the remainder decays at $\max\{\rho_f,a^3\}$ (\cref{tab:rates}). In SL this is $\rho_f=0.1556$ of the phase mode $(0,1)$, for all four states; on the interval it would be $a^3$. In FHN this is $\rho_f=0.529$ of the lateral mode, which the initial states of \cref{sec:models} excite too weakly; this factor is therefore fitted for states with a stronger lateral part (\cref{sec:res-domain}).

The second-order term is what a detector of the mean field records when the slowest mode has zero mean. If $\langle v(s)\rangle=0$ for all $s$, the spatial mean of \eqref{eq:second-order-expansion} is
\begin{equation}
    \bigl\langle\PhiFlow^tu-\gamma(t+\Theta(u))\bigr\rangle=e^{2\lambda_\star t}\psi(u)^2\,\bigl\langle w(t+\Theta(u))\bigr\rangle+O(\eta_2^{t/T}),
    \label{eq:blind-probe}
\end{equation}
with $\eta_2$ as in \cref{thm:main}\,(ii). The detector is blind to the leading Floquet term and measures the square of the amplitude, and the same holds for every continuous linear measurement that vanishes on $v(s)$ for all $s$. In SL the slowest mode has zero spatial mean, and the observable can be made independent of the phase. With the mean field $M(t)=\langle W\rangle$ and the coefficient $C_1(t)=(2/|\Omega|)\int_\Omega W\cos(\pi x/L_x)\dd x\dd y$ of the slowest mode in the complex field, \eqref{eq:sl-w} gives
\begin{equation}
    \frac{1-|M(t)|}{|C_1(t)|^2}\longrightarrow\frac{1}{4(1+\lambda_\star)}=0.2840909\ldots,
    \label{eq:sl-ratio}
\end{equation}
with an error of order $(\max\{\rho_f,a^3\}/a^2)^{t/T}$. The ratio involves neither the phase nor the normalization of $\psi$, and it is the same for every initial state. \Cref{fig:second-order}(c) shows that it reaches $0.28410$--$0.28411$ for three states between $t=4T$ and $t=7T$, and $0.28419$ for the near state, against the limit $0.28409$, before amplified rounding errors take over.

\subsection{Equal phase and equal amplitude}
\label{sec:res-corollary}

\begin{figure}[t]
\centering
\fig{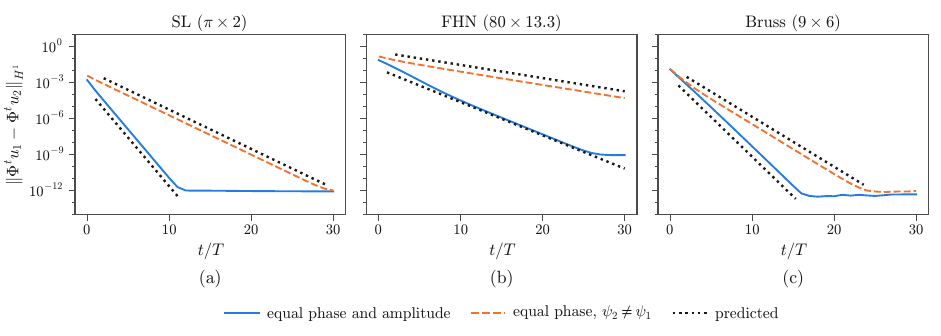}
\caption{Equal phase (E7). Distance of two solutions, sampled once per period, with equal phase and equal amplitude (solid) or with different amplitudes, $\psi(u_2)=1.1\,\psi(u_1)$ ($1.05\,\psi(u_1)$ in FHN) (dashed). The dotted lines show $\rho_f^{t/T}$ and $a^{t/T}$. With equal amplitudes the distance decays at the rate of the second transverse mode, as stated in \cref{thm:main}\,(iii).}
\label{fig:corollary}
\end{figure}

This subsection tests \cref{thm:main}\,(iii) (E7). We take as $u_1$ the farther state after four periods and set $u_2=\PhiFlow^{t_2}(u_1+y+b\,v(\Theta(u_1)))$ with a fixed smooth perturbation $y$. The time $t_2\in[T/2,3T/2)$ makes the phases equal, and $b$, found by a secant iteration, gives $u_2$ either the amplitude of $u_1$ or the amplitude $1.1\,\psi(u_1)$ ($1.05\,\psi(u_1)$ in FHN), to $10^{-9}$. \Cref{fig:corollary} shows the distance $\|\PhiFlow^tu_1-\PhiFlow^tu_2\|$. For equal amplitudes it decays at the factor $\rho_f$ of the second transverse mode, and for different amplitudes at $a$ (\cref{tab:rates}). In SL, FHN and Bruss ($20\times13$) the second mode varies along $y$, so that this test measures the decay of a mode that has no counterpart on an interval.

\subsection{Domain size, exchange of the slowest mode and lateral instability}
\label{sec:res-domain}

\begin{figure}[t]
\centering
\fig{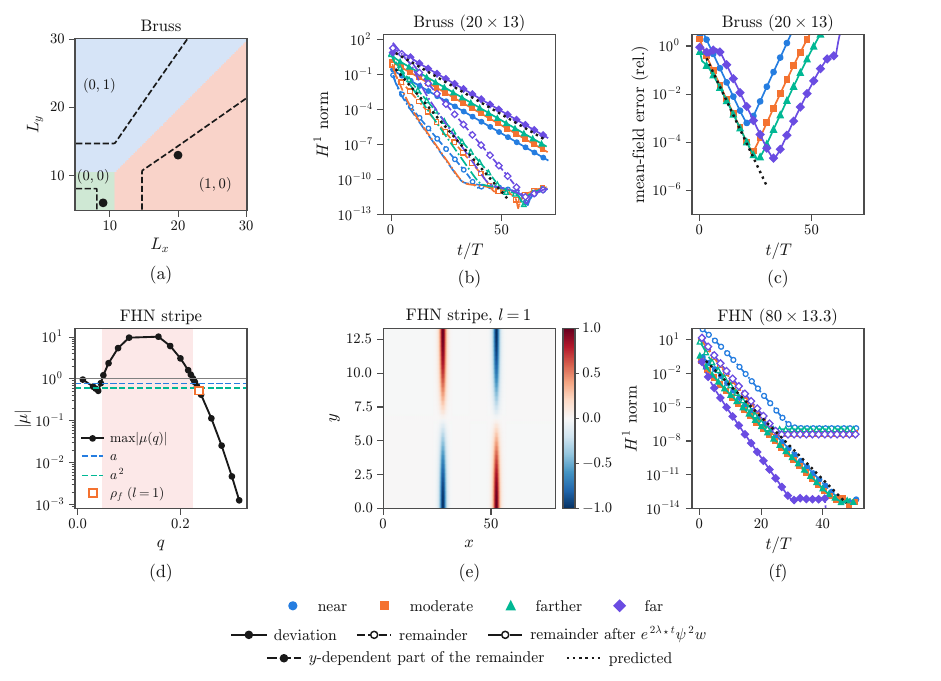}
\caption{The size of the domain. (a) Slowest transverse mode of the Brusselator on the rectangle $L_x\times L_y$, which is the uniform amplitude mode $(0,0)$ or one of the phase-diffusion modes $(1,0)$ and $(0,1)$. Between the dashed curves $\rho_f>a^2$, outside them $\rho_f<a^2$, and the dots mark $9\times6$ and $20\times13$. (b) Floquet expansion for Bruss ($20\times13$), as in \cref{fig:expansion}. (c) Largest difference over each period between the scaled mean deviation $e^{-2\lambda_\star t}\langle\delta u\rangle/\psi^2$ and its limit $\langle w_u\rangle(t+\Theta)$, relative to $\max|\langle w_u\rangle|$, for Bruss ($20\times13$). The dotted line shows $(0.383/a^2)^{t/T}$, with the multiplier $0.383$ of the uniform amplitude mode, and the growth beyond the minimum is the amplification of rounding errors. (d) Largest modulus of the multipliers of the block with wavenumber $q$ along $y$ for the FHN stripe. The unstable band is shaded, and the square marks the block $l=1$ for $L_y=13.3$. (e) $u$ component (color) of the Floquet vector of the block $l=1$ at $s=0$ for the FHN stripe with $L_y=13.3$, normalized to maximum one. (f) $y$-dependent part $R-\langle R\rangle_y$ of the first remainder in FHN, which contains only the modes $l\ge1$ (filled markers), and the remainder after the second-order term (open markers), for the initial states of \cref{sec:models}. The dotted line shows the factor $0.529$ of the lateral mode. The far state is even in $x$ and does not excite the lateral mode, which is odd; its $y$-dependent part decays at the next multiplier of the block $l=1$, $0.408$.}
\label{fig:domain}
\end{figure}

This subsection repeats all tests for Bruss ($20\times13$), in which the slowest mode and the regime of the remainder change, and determines the widths for which the FHN stripe satisfies \cref{ass:transverse-stability}. In the Brusselator the multipliers depend on the rectangle only through $|\xi_{kl}|^2$. The multiplier of the uniform amplitude mode does not depend on the size, while the phase-diffusion multiplier of the longest wave, with $|\xi|=\pi/\max\{L_x,L_y\}$, increases with the size and approaches one. The two are equal when the longer side is $10.7$ (\cref{fig:domain}(a)). On smaller rectangles the amplitude mode is the slowest one, as in Bruss ($9\times6$). On larger ones it is a phase-diffusion mode, as in SL, and the amplitude $\psi$ then measures a different property of the state. The regime of the remainder changes as well, along the dashed curves of \cref{fig:domain}(a). For Bruss ($20\times13$) the initial states and the probe section are constructed as before. Here $a$ is the multiplier of the phase-diffusion mode $(1,0)$, $\rho_f$ that of the phase-diffusion mode $(0,1)$ along $y$, and the uniform amplitude mode, with $0.383$, comes only fourth (\cref{tab:cases}).

The predicted rates are found again, with the roles of the modes exchanged (last column of \cref{tab:rates}; Floquet expansion in \cref{fig:domain}(b)). Of the accelerations found in SL, the one that rests on the reflection $x\mapsto L_x-x$ alone is present, and the linear seed converges at $a^2$. The two that use the rotation symmetry of SL are absent, and the linear isochron and the return times show the general rates $a^2$ and $a$. The second remainder and the distance of two solutions with equal phase and amplitude decay at $\rho_f=0.536$ of the mode $(0,1)$; on the interval of length $20$ these factors are $a^3=0.468$ and $0.383$. The mean over $y$ of the scaled remainder agrees with $w$ to $5\times10^{-5}$--$2.4\times10^{-4}$. Of the $34$ fitted factors, $30$ agree with the predictions to within $1\%$ and $33$ to within $5\%$. The exception is the linear-isochron phase of the far state, with $0.526$. Its error decays at $0.602$--$0.603$ per period for $n=17$--$39$. The ratio then falls to $0.37$ at $n=50$ as the error crosses zero at $n=51$, at the rounding level of the reference phase. As a result, the fit window, which ends at the numerical floor, falls on the curved part of the sequence.

Since the slowest mode has zero spatial mean, the mean field is blind to the leading Floquet term and records $\psi^2$, by \eqref{eq:blind-probe}. \Cref{fig:domain}(c) shows how the scaled mean deviation $e^{-2\lambda_\star t}\langle u-\gamma_u(t+\Theta)\rangle/\psi^2$ approaches $\langle w_u\rangle(t+\Theta)$. The difference decays at the factor $0.635$--$0.636$ per period for the near and the moderate state and at $0.640$--$0.646$ for the other two, and it reaches $2\times10^{-5}$--$4\times10^{-5}$ of $\max|\langle w_u\rangle|$ ($5\times10^{-4}$ for the near state, whose amplitude is the smallest). This is faster than the general factor $\max\{\rho_f,a^3\}/a^2=0.889$ that follows from \eqref{eq:blind-probe}. The mode $(0,1)$, the cross terms of $(1,0)$ and $(0,1)$, and the third-order term, which is odd under $x\mapsto L_x-x$ like $v$, all have zero mean. The leading correction to the mean comes from the uniform amplitude mode, with the factor $0.383/a^2=0.636$.

The FHN stripe is stable only on narrow rectangles. Block $l$ of its monodromy matrix is the linearization of the spot on the interval with the additional decay $-q^2\mathcal D$, $q=l\pi/L_y$. Its largest multiplier exceeds one for $0.048<q<0.225$, with a maximum of $10.2$ per period at $q\approx0.16$ (\cref{fig:domain}(d)), so a stripe whose fronts are modulated along their length with such a wavenumber is unstable. This is the transverse instability of fronts in FitzHugh--Nagumo media with a slow inhibitor that diffuses over long distances, which produces labyrinthine patterns \cite{hagbergmeron1994}. On a rectangle only the wavenumbers $l\pi/L_y$ occur. Since the unstable band is wider than a factor of two, the stripe is stable if and only if $\pi/L_y>0.2247$, that is, $L_y<13.98$. For $L_y=13.3$ the block $l=1$ has the multiplier $0.529$, the second transverse multiplier of the stripe, and its Floquet vector is an undulation of the two fronts (\cref{fig:domain}(e)). As $L_y$ increases, this multiplier passes $a^2$ at $L_y\approx13.4$ and $a$ at $L_y\approx13.7$. On rectangles of width between $13.7$ and $13.98$ the lateral undulation is the slowest mode, and the amplitude then measures it rather than the breathing.

The fits of FHN reflect this mode. The distance of two solutions with equal phase and amplitude decays at $0.526$, close to the lateral multiplier (\cref{tab:rates}). The initial states of \cref{sec:models} excite the lateral mode only weakly. The $y$-dependent part of their remainder decays at $0.5288$--$0.5290$ per period, as predicted, but it is still only $(1$--$3)\times10^{-8}$ at $t=24T$ (\cref{fig:domain}(f)), at or below the floor of the second remainder. Over the whole fit window the second remainder of these states is therefore dominated by the third-order term of the breathing mode and decays at $0.466$--$0.472$, close to $a^3=0.469$. For this factor we add $2F_s(x)\cos(\pi y/L_y)$ to each state and recompute $\psi$ with the linear seed. Here $F_s$ is the Floquet vector of the block $l=1$ at the phase $s_0$ of \cref{sec:states} (for the far state, at its asymptotic phase $0.284T$), normalized so that the maximum of its $u$ component is one. The second remainders of these laterally excited states decay at $0.512$--$0.530$, within $3.2\%$ of $\rho_f$ (\cref{tab:rates}), and their deviation, first remainder and $y$-dependent part keep the predicted factors to within $1\%$.

\subsection{Accuracy and summary}
\label{sec:accuracy}

The tests above compare quantities of the same discrete system, and their accuracy is set by amplified rounding errors and, for the return times, by the offset discussed in \cref{sec:res-section}. The accuracy of the amplitudes as approximations of the partial differential equation is a separate question, which is examined in \cref{app:resolution}; the last three columns of \cref{tab:accuracy} show how the amplitudes depend on the resolution. The time discretization is of fourth order, and the amplitudes are accurate to about $10^{-4}$ in FHN, where the heterogeneity $\beta(x)$ and the long period limit the accuracy, and to $10^{-6}$ or better in SL and Bruss.

\begin{table}[t]
\centering
\footnotesize
\setlength{\tabcolsep}{3.5pt}
\begin{tabular}{@{}lccccccc@{}}
\toprule
 & seeds & Koopman & gradient & inversion & \multicolumn{3}{c}{change of $\psi$ with}\\
 & (E3) & relation (E4) & (E5) & formula (E6) & $N_x$ & $K$ & $N_y$ \\
\midrule
SL ($\pi\times 2$) & $1.1\times10^{-10}$ & $6.2\times10^{-13}$ & $6.6\times10^{-10}$ & $5.0\times10^{-12}$ & $1.3\times10^{-12}$ & $5.8\times10^{-9}$ & $5.4\times10^{-13}$ \\
FHN ($80\times 13.3$) & $3.1\times10^{-8}$ & $1.0\times10^{-8}$ & $3.8\times10^{-6}$ & $2.0\times10^{-6}$ & $2.5\times10^{-5}$ & $5.9\times10^{-4}$ & $3.4\times10^{-8}$ \\
Bruss ($9\times 6$) & $7.9\times10^{-9}$ & $6.5\times10^{-9}$ & $3.9\times10^{-8}$ & $9.3\times10^{-8}$ & $4.4\times10^{-9}$ & $1.5\times10^{-9}$ & $1.1\times10^{-8}$ \\
\bottomrule
\end{tabular}
\caption{Accuracy, largest value over the initial states. Columns 2--5 give the relative difference of the reference values of $\psi$ obtained from the linear and from the quadratic seed (E3), the relative violation of the Koopman relation (E4), the error of the gradient on the orbit relative to $\max|q(s)[\cdot]|$ (E5), and the best relative accuracy of the inversion formula (E6). Columns 6--8 give the largest relative change of $\psi$ when $N_x$ is halved or doubled ($N_x=192$ and $320$ in FHN), when $K$ is halved or doubled, and when $N_y=32$ is replaced by $48$ and $64$, for the moderate and the farther state.}
\label{tab:accuracy}

\end{table}

Altogether, SL, FHN and Bruss ($9\times6$) provide $97$ fitted decay factors for which the theory makes a prediction, counting every estimator and every initial state (for the second remainder of FHN, the laterally excited states). The $34$ factors of Bruss ($20\times13$) are counted separately in \cref{sec:res-domain}. Of the $97$, $62$ test \cref{thm:main} directly (E3, E6, E7) and $35$ through the estimates \eqref{eq:phase-returns}--\eqref{eq:any-section} (E2, E3S). The relations \eqref{eq:adjoint-floquet} and the formulas \eqref{eq:adjoint-amplitude-limit} and \eqref{eq:blind-probe} are tested through the accuracies of \cref{tab:accuracy} and the limits of \cref{sec:res-second,sec:res-domain}. Of the $97$, $94$ agree with the prediction to within $5\%$, and $80$ of these to within $1\%$. Of the three beyond $5\%$, one is faster than predicted, which is compatible with the theory, since the predicted rates are upper bounds. It is the remainder of the near state of SL, whose small amplitude lets the faster mode $(0,1)$ dominate the fit window (\cref{sec:res-expansion}). The two slower ones come from fit windows that are not yet asymptotic. They are the linear-isochron phase of the moderate state of SL, which reaches the rounding level after three periods (\cref{sec:res-phase}), and the quadratic seed of the near state of FHN, whose successive ratios approach $a$ only after the fit window (\cref{sec:res-amplitude}). Within $5\%$ the deviations have both signs, $56$ factors being smaller and $38$ larger than predicted.

\FloatBarrier
\section{Physical interpretation}
\label{sec:interpretation}

\paragraph{What the amplitude measures.} In SL the slowest mode is the longest-wave phase-diffusion mode. Its Floquet vector is $v(s)=\omega_0^{-1}\cos(\pi x/L_x)\,\dot\gamma(s)$, a spatially modulated time shift, and near the orbit $\psi(u)$ is the coefficient of $\cos(\pi x/L_x)$ in the local phase $\arg W(x,y)$. The amplitude is therefore the nonlinear continuation, to the whole basin, of the size of the long-wave phase inhomogeneity of the pattern, and its decay is Kuramoto's phase diffusion. In Bruss ($9\times6$) the slowest mode is spatially uniform, and $\psi$ is the isostable coordinate of the kinetics extended to nonuniform states. It grows without bound near the unstable uniform steady state inside the limit cycle, which lies on the boundary of the basin; this is why the amplitude of the far state is large (\cref{tab:states}). In FHN the slowest mode is the breathing of the stripe, and $\psi$ measures how strongly a perturbation excites it. In none of the examples does $\psi$ measure the size of the oscillation itself.

\paragraph{The size of the domain.} Phase-diffusion multipliers approach one as the system grows, $1-a\approx\alpha_{\mathrm K}(\pi/L)^2T$, where $L$ is the longer side and $\alpha_{\mathrm K}$ the phase diffusion coefficient ($\alpha_{\mathrm K}=d$ in SL). Every rate in \cref{tab:rates} therefore degrades as $L$ increases, and the return depth needed for a given accuracy grows like $L^2$. On an unbounded domain the transverse spectrum reaches one and the relaxation becomes algebraic \cite{gallayscheel2011}; the present theory does not apply there. Conversely, in small systems the uniform amplitude mode can be the slowest one, and the meaning of $\psi$ changes with the size of the domain. A pattern with fronts can also lose stability along its fronts. The FHN stripe is stable only on rectangles narrower than $13.98$, and just below this width the lateral undulation of its fronts becomes the slowest mode (\cref{sec:res-domain}). On a rectangle, the transverse modes along the second direction thus decide both the rates of \cref{thm:main} and the existence of the stable pattern.

\paragraph{Estimating phase and amplitude from data.} The estimators \eqref{eq:phase-returns} and \eqref{eq:any-section} use only the crossing times of a probe signal and the states at these crossings, together with the left eigenvector $q_\star$; the isochron is not needed. If the detected state at a crossing carries a systematic offset or noise of relative size $\delta$, the error of \eqref{eq:any-section} after $m$ crossings behaves like $Ca^m+\delta a^{-m}$. The best depth is therefore $m_*\approx\log(\delta/C)/(2\log a)$, and the best accuracy is about $2\sqrt{C\delta}$. For FHN, the values of $C$ and $\delta$ fitted in \cref{sec:res-section} give $m_*=34$--$39$ and best accuracies that agree with the minima observed there.

\paragraph{Relation to phase--amplitude reduction.} The phase--amplitude reduction of \cite{nakao2021phase,shirasaka2017} describes the response of a pattern to weak forcing by the sensitivity functions $Z$ and $q$ on the periodic orbit. It reconstructs the state as the orbit plus the amplitude times the Floquet vector. \Cref{thm:main}\,(ii) quantifies the error of this reconstruction for the unforced system, and it shows that adding the square of the amplitude times $w$ removes the leading part of the error when $\rho_f<a^2$.

\section{Conclusions}
\label{sec:conclusions}

We have computed the phase and the amplitude of oscillatory patterns in three reaction--diffusion systems on rectangles, the diffusive Stuart--Landau equation, an oscillating FitzHugh--Nagumo stripe and the Brusselator. Every rate predicted by \cref{thm:main} was tested, directly and through the formulas that follow from it, in both regimes of the remainder. All but three of the $97$ fitted factors agree with the predictions to within five percent, and four out of five agree to within one percent. The deviations are explained by a small amplitude, by fit windows that are not yet asymptotic, or by numerical floors whose size and location are understood. For a real and simple slowest transverse multiplier, the amplitude assumed in phase--amplitude reduction is thus a well-defined and computable quantity. It is the coefficient of the slowest Floquet mode in the long-time expansion of every solution, the remainder of this expansion decays per period by any factor larger than $\max\{\rho_f,a^2\}$, and its leading part $\psi^2w$ is explicit when $\rho_f<a^2$. In the Brusselator the size of the rectangle decides whether the amplitude measures the uniform amplitude relaxation or a long-wave phase inhomogeneity, and the width of the FitzHugh--Nagumo stripe is limited by a lateral instability of its fronts.

In practice, the phase of an oscillatory pattern can be obtained from crossing times of a single local signal, the amplitude from the states at the same crossings, and the square of the amplitude from mean-field measurements alone. The number of returns used should be adapted to the accuracy of the data, as described in \cref{sec:interpretation}. Natural extensions are a slowest complex pair of multipliers, higher-order amplitudes, periodic orbits that depend on both directions, such as oscillating spots, target waves and spirals \cite{nakao2014}, three-dimensional patterns, and systems with continuous symmetries such as traveling breathers \cite{arai2025}.

\section*{Code availability}

\sloppy The code and the Jupyter notebooks that produce all figures and tables of this paper are available at \url{https://github.com/TalkingDoll/Floquet_Koopman_Amplitudes}. The notebooks also contain the same tests for the three models on intervals and for the FitzHugh--Nagumo model at $\epsilon=0.0295$, where the two slowest rates are close and several fitted factors are dominated by the faster mode over the computed range.\par\fussy

\section*{Acknowledgments}

Y.X. acknowledges support from JST CREST Grant No.~JPMJCR24Q1 and No.~JPMJCR24Q6, including the AIP Challenge Program.

\appendix

\section{Functional setting}
\label{app:setting}

We consider $\dot u=Au+F(u)$ on a real Banach space $\X$, where $A$ generates an analytic semigroup, $c_0I-A$ is sectorial and invertible for some real $c_0$, $\Xa\coloneqq D((c_0I-A)^\alpha)$ with $0\le\alpha<1$ and the graph norm, and $F:\mathcal O\to\X$ is $C^r$ on an open set $\mathcal O\subset\Xa$, with $r\ge2$ ($r\ge3$ for \eqref{eq:second-order-expansion}). This equation generates a jointly continuous semiflow $\PhiFlow^t$ on an open positively invariant subset of $\Xa$, and near every point $(t_0,u_0)$ with $t_0>0$ the map $(t,u)\mapsto\PhiFlow^tu$ is $C^r$ \cite[Corollary~3.4.6]{henry1981}. Only these properties are used; no inverse of a positive-time map is needed.

For \eqref{eq:rd} we take $\X=L^2(\Omega;\R^n)$ and $A=\mathcal D\Delta$ with Neumann conditions. With the cosine coefficients $\hat u_k$ and the wave vectors $\xi_k$ of $\Omega$, an equivalent norm of $\Xa$ is $\bigl(\sum_k(1+|\xi_k|^2)^{2\alpha}|\hat u_k|^2\bigr)^{1/2}$, and even reflection identifies $\Xa$ with the even functions in $H^{2\alpha}$ of the torus of twice the size. We take $\alpha=1/2$ on an interval, so that $\Xa=H^1$, and $\tfrac12<\alpha<\tfrac34$ on a rectangle. Since $4\alpha$ exceeds the dimension of $\Omega$, $C_\alpha^2\coloneqq\sum_k(1+|\xi_k|^2)^{-2\alpha}<\infty$, and the Cauchy--Schwarz inequality gives $\sum_k|\hat u_k|\le C_\alpha\|u\|_{\Xa}$. Hence states are continuous functions and point values are continuous functionals. The same bound for the Fourier coefficients of the reflected functions, together with $(1+|\xi+\zeta|^2)^\alpha\le2^\alpha\bigl((1+|\xi|^2)^\alpha+(1+|\zeta|^2)^\alpha\bigr)$ and Young's inequality $\|\hat u*\hat v\|_{\ell^2}\le\|\hat u\|_{\ell^2}\|\hat v\|_{\ell^1}$, gives $\|uv\|_{\Xa}\le C\|u\|_{\Xa}\|v\|_{\Xa}$, so $\Xa$ is an algebra. A polynomial nonlinearity whose coefficients lie in $\Xa$ is therefore a $C^\infty$ map from $\Xa$ into $\Xa\subset\X$. Constant coefficients qualify, and so does $\beta(x)$ in \eqref{eq:fhn}, whose reflection lies in $H^s$ for every $s<3/2$, hence in $\Xa$. On a rectangle, $H^1$ has none of these properties. Since $\alpha\ge1/2$, $H^1$ norms are bounded by $\Xa$ norms; distances are taken in $\Xa$.

Positive-time regularity implies that $\gamma$ is $C^r$ with values in $\Xa$. Differentiating $\PhiFlow^t(\gamma(s))=\gamma(s+t)$ in $s$ gives $D\PhiFlow^t(\gamma(s))\dot\gamma(s)=\dot\gamma(s+t)$, so a zero of $\dot\gamma$ would propagate to all later times and, by periodicity, to all times; hence $\dot\gamma(s)\ne0$, and $M_0\dot\gamma(0)=\dot\gamma(0)$. Uniqueness of forward evolution and the minimality of $T$ imply that $\gamma$ is injective modulo $T$. Spectra are taken after complexification. Since $\mu_\star\ne1$, the multiplier $\mu_\star$ is also an algebraically simple eigenvalue of $M_0$, with the Riesz projection $q_\star(\cdot)e_\star$, and applying $q_\star$ to $M_0\dot\gamma(0)=\dot\gamma(0)$ gives $q_\star(\dot\gamma(0))=0$. For $t>s$ the operator $\mathcal V(t,s)$, the solution operator of $\dot y=Ay+DF(\gamma(\sigma))y$ from time $s$ to time $t$, extends to a bounded operator from $\X$ into $\Xa$ by parabolic smoothing \cite[Chapter~7]{henry1981}. For \eqref{eq:rd} this is elementary, because $DF(\gamma(\sigma))$ is multiplication by a bounded matrix function and $e^{t\mathcal D\Delta}$ maps $L^2$ into $\Xa$ with norm $O(t^{-\alpha})$, so that the variation-of-constants formula gives the bound.

If $\mu_\star<0$, then $\lambda_\star=T^{-1}\log|\mu_\star|+i(n+\tfrac12)\omega$ for a fixed $n\in\Z$, and $\psi$ and $v$ are complex. \Cref{thm:main}\,(i), (iii), \eqref{eq:floquet-state-asymptotics}, \eqref{eq:adjoint-floquet} and the formulas \eqref{eq:phase-returns}--\eqref{eq:adjoint-amplitude-limit} hold with the same arguments, which use only $e^{\lambda_\star T}=\mu_\star$. Another choice of $n$ replaces $\psi$ by $e^{ik\omega\Theta}\psi$ and $v(s)$ by $e^{-ik\omega s}v(s)$, $k\in\Z$, so the uniqueness refers to a fixed exponent, and the leading term $e^{\lambda_\star t}\psi(u)v(t+\Theta(u))$ does not depend on $n$; it is real by the end of the proof of \eqref{eq:floquet-state-asymptotics}. The second-order statements are formulated for $\mu_\star>0$.

\section{Proofs}
\label{app:proofs}

This appendix proves \cref{thm:main}. Routine estimates are condensed, and constants $C$ may change from line to line. The asymptotic phase needs only $\rho(\overline M_0)<1$; all other statements use \cref{ass:transverse-stability} in full.

\paragraph{Relation to earlier results.} For limit cycles in finite dimensions, Kvalheim and Revzen proved existence and uniqueness of the eigenfunction \cite[Proposition~7]{kvalheim2021}. They also noted that it is the pointwise limit of normalized iterates of the return map on an isochron \cite[Remark~10]{kvalheim2021}, which is the limit by which isostable coordinates are defined \cite[Eq.~(24)]{wilsonermentrout2018}. No rate is given there. For a map with a stable fixed point in a Banach space, the local existence of the eigenfunction follows from \cite[Theorem~2.1]{buza2025}. The proof below yields, in addition, uniqueness in the class $C^1$, the rate $a^m$ and the convergence in $C^r$. The first-order term of \eqref{eq:floquet-state-asymptotics} appears formally in \cite[Eq.~(39)]{wilsonermentrout2018}, \cite[footnote~1]{nakao2021phase} and \cite[Eq.~(10)]{wilson2020}, and the equation \eqref{eq:w-equation} in \cite[Eq.~(17)]{wilson2020}; the remainder estimates are new. For \cref{thm:main}\,(iii), an invariant foliation with a one-sided rate estimate near periodic orbits of the Navier--Stokes equations is constructed in \cite[Theorem~4.13]{buza2024ssm}.

\subsection{Asymptotic phase and return times}

\begin{lemma}[Asymptotic phase]
\label{lem:phase}
If $\rho(\overline M_0)<1$, the basin $\Basin$ is open, and there is a unique map $\Theta:\Basin\to\R/(T\Z)$ such that \eqref{eq:phase-tracking} holds for every $u\in\Basin$. The map $\Theta$ is $C^r$ and satisfies \eqref{eq:phase-shift}.
\end{lemma}

The convergence with an asymptotic phase is classical \cite[Theorem~8.2.3]{henry1981}; the proof below also gives the regularity of $\Theta$ and the return times \eqref{eq:return-times} of a transverse section.

\begin{proof}
Choose $\ell\in\Xa^*$ with $\ell(\dot\gamma(0))=1$ and let $\mathcal S\coloneqq u_\star+\Ker\ell$. The implicit function theorem at $(T,u_\star)$ gives a $C^r$ function $\tau$ near $u_\star$ with $\tau(u_\star)=T$ and $\PhiFlow^{\tau(u)}u\in\mathcal S$. The return map $\Pret(u)\coloneqq\PhiFlow^{\tau(u)}u$ on $\mathcal S$ is $C^r$, fixes $u_\star$, and $D\Pret(u_\star)x=M_0x-\ell(M_0x)\dot\gamma(0)$ for $x\in\Ker\ell$. The quotient projection restricted to $\Ker\ell$ is an isomorphism onto $\Xa/\operatorname{span}\{\dot\gamma(0)\}$ that conjugates $D\Pret(u_\star)$ to $\overline M_0$.

Fix $\rho(\overline M_0)<\beta_0<\beta<1$. In the equivalent norm $\|x\|_*\coloneqq\sup_{n\ge0}\beta_0^{-n}\|D\Pret(u_\star)^nx\|$ on $\Ker\ell$ we have $\|D\Pret(u_\star)\|_*\le\beta_0$. On a small ball $\mathcal S_0\subset\mathcal S$ about $u_\star$, $\|D\Pret\|_*\le\beta$, the derivatives of $\Pret$ and $\tau$ up to order $r$ are bounded, and $T/2<\tau<3T/2$. Then $\Pret(\mathcal S_0)\subset\mathcal S_0$ and
\begin{equation}
    \|\Pret^nu-u_\star\|_*\le\beta^n\|u-u_\star\|_*,\qquad
    \sup_{\mathcal S_0}\|D^k\Pret^n\|_*\le C_k\beta^n\quad(1\le k\le r,\ n\ge0).
    \label{eq:affine-section-contraction}
\end{equation}
For $k=1$ this is the chain rule. For $k\ge2$, every term of $D^k(\Pret\circ\Pret^n)$ other than $D\Pret(\Pret^n)D^k\Pret^n$ contains at least two derivatives of $\Pret^n$ of order less than $k$, so by induction $d_n\coloneqq\sup\|D^k\Pret^n\|_*$ satisfies $d_{n+1}\le\beta d_n+C\beta^{2n}$, and $\beta^{-n}d_n$ is bounded. Since $\tau(u_\star)=T$, \eqref{eq:affine-section-contraction} shows that the series $b(u)\coloneqq\sum_{j\ge0}\bigl(\tau(\Pret^ju)-T\bigr)$ converges in $C^r(\mathcal S_0)$, with $b(u_\star)=0$ and $b(u)-b(\Pret u)=\tau(u)-T$. The return times $t_n\coloneqq\sum_{j<n}\tau(\Pret^ju)$ therefore satisfy $\PhiFlow^{t_n}u=\Pret^nu$ and
\begin{equation}
    t_n=nT+b(u)-b(\Pret^n u).
    \label{eq:return-times}
\end{equation}
For $n\ge1$ and $t_n\le t<t_{n+1}$ let $s\coloneqq t-t_{n-1}\in[T/2,3T]$ and $x\coloneqq\Pret^{n-1}u$. Then $\PhiFlow^tu=\PhiFlow^sx$ and, by \eqref{eq:return-times}, $\gamma(t-b(u))=\gamma(s-b(x))$. The maps $\PhiFlow^s$, $s\in[T/2,3T]$, have a common Lipschitz constant on a ball about $u_\star$ that contains $\mathcal S_0$ after shrinking, and $b$ and $\gamma$ are Lipschitz, so $\|\PhiFlow^tu-\gamma(t-b(u))\|\le\|\PhiFlow^sx-\PhiFlow^su_\star\|+\|\gamma(s)-\gamma(s-b(x))\|\le C\beta^n$. Thus \eqref{eq:phase-tracking} holds on $\mathcal S_0$ with $\Theta=-b$. The shift is unique modulo $T$, because two shifts $\theta_1,\theta_2$ give $\gamma(kT+\theta_1)-\gamma(kT+\theta_2)\to0$, so that $\gamma(\theta_1)=\gamma(\theta_2)$.

For $s\in[0,T)$, $\PhiFlow^{2T-s}\gamma(s)=u_\star$, and the implicit function theorem at $(2T-s,\gamma(s))$ gives a neighborhood $U_s$ of $\gamma(s)$ and a $C^r$ function $\tau_s>0$ on it with $\PhiFlow^{\tau_s(\tilde u)}\tilde u\in\mathcal S_0$. The union of the $U_s$ is an open neighborhood of the compact set $\Gam$ contained in $\Basin$. For $u\in\Basin$ there are therefore $t_*>0$ and $s$ with $\PhiFlow^{t_*}u\in U_s$, and by continuity $\PhiFlow^{t_*}\tilde u\in U_s$ for $\tilde u$ in a neighborhood $V$ of $u$. Hence $V\subset\Basin$, the basin is open, and with $\sigma\coloneqq t_*+\tau_s\circ\PhiFlow^{t_*}$ the function $\Theta(\tilde u)\coloneqq-b(\PhiFlow^{\sigma(\tilde u)}\tilde u)-\sigma(\tilde u)$ is $C^r$ on $V$ by positive-time regularity and satisfies \eqref{eq:phase-tracking}. By uniqueness of the shift these local definitions agree, and \eqref{eq:phase-shift} follows from \eqref{eq:phase-tracking} applied at $\PhiFlow^tu$ and at $\gamma(s)$.
\end{proof}

\subsection{The return iteration}

Let $\theta$ be a real lift of $\Theta$ near $u_\star$ with $\theta(u_\star)=0$. By \eqref{eq:phase-shift}, $D\theta(u_\star)\dot\gamma(0)=1$, so $E\coloneqq\Ker D\theta(u_\star)$ is a closed complement of $\operatorname{span}\{\dot\gamma(0)\}$. The implicit function theorem for $(x,c)\mapsto\theta(u_\star+x+c\dot\gamma(0))$ on $E\times\R$ gives a $C^r$ function $g$ near $0$ in $E$ with $g(0)=0$ and $Dg(0)=0$ such that $\Sigma$ is near $u_\star$ the image of the chart $\iota(x)\coloneqq u_\star+x+g(x)\dot\gamma(0)$. Differentiating $\theta\circ\PhiFlow^T=\theta$ at $u_\star$ gives $D\theta(u_\star)M_0=D\theta(u_\star)$, so $E$ is invariant under $M_0$, as is $\operatorname{span}\{\dot\gamma(0)\}$. The map $P$, the restriction of $\PhiFlow^T$ to a submanifold that it maps into itself, is $C^r$ near $u_\star$ with $\mathcal L\coloneqq DP(u_\star)=\restr{M_0}{E}$, and the quotient projection restricted to $E$ conjugates $\mathcal L$ to $\overline M_0$, so that $\spec(\mathcal L)=\spec(\overline M_0)$. Applying $D\theta(u_\star)$ to $M_0e_\star=\mu_\star e_\star$ with $\mu_\star\ne1$ gives $e_\star\in E$. On $E$ we use the projections $\Pi x\coloneqq q_\star(x)e_\star$ and $Q\coloneqq I-\Pi$, which commute with $\mathcal L$, and $E_f\coloneqq QE$, on which $\rho(\restr{\mathcal L}{E_f})=\rho_f$. In the chart $P$ becomes $f\coloneqq\iota^{-1}\circ P\circ\iota$, with $f(0)=0$ and $Df(0)=\mathcal L$.

\begin{lemma}[Return iteration on the isochron]
\label{lem:return-iteration}
Let $p$ be a real $C^r$ function near $u_\star$ in $\Sigma$ with $p(u_\star)=0$ and $Dp(u_\star)=q_\star$ on $E$. There is a neighborhood $\Sigma_0$ of $u_\star$ in $\Sigma$ with $P(\Sigma_0)\subset\Sigma_0$ on which the functions $\chi_m$ of \eqref{eq:section-laplace} converge in $C^r$ to a function $\chi$ with $\chi\circ P=\mu_\star\chi$ and $D\chi(u_\star)=q_\star$ on $E$, and
\begin{equation}
    \|\chi_m-\chi\|_{C^k(\Sigma_0)}\le C_ka^m,\qquad 0\le k\le r,\ m\ge0 .
    \label{eq:chi-rate}
\end{equation}
The limit is the only $C^1$ function near $u_\star$ in $\Sigma$ with these two properties.
\end{lemma}

\begin{proof}
Since $\mu_\star$ is algebraically simple and $\rho(\restr{\mathcal L}{E_f})=\rho_f<a$, $\|\mathcal L^m\|\le Ca^m$, so $\|x\|_a\coloneqq\sup_{m\ge0}a^{-m}\|\mathcal L^mx\|$ is an equivalent norm on $E$ with $\|\mathcal L\|_a\le a$; we use it below. Fix $\beta\in(a,1)$ and a ball $B$ about $0$ on which $\|Df\|_a\le\beta$ and the derivatives of $f$ and of $p\circ\iota$ up to order $r$ are bounded. Then $f(B)\subset B$, $\|f^m(x)\|_a\le\beta^m\|x\|_a$, hence $\|Df(f^m(x))\|_a\le a+C\beta^m$, and the chain rule gives $\|Df^m(x)\|_a\le a^m\prod_{k<m}(1+Ca^{-1}\beta^k)\le C_1a^m$. Integration along the segment from $0$ to $x$ gives the first estimate in
\begin{equation}
    \|f^m(x)\|_a\le C_1a^m\|x\|_a,
    \qquad
    \sup_B\|D^j f^m\|_a\le C_ja^m
    \quad (1\le j\le r).
    \label{eq:exact-iterate-decay}
\end{equation}
The second follows by induction on $j$. Every term of $D^j(f\circ f^m)$ other than $Df(f^m)D^jf^m$ contains at least two derivatives of $f^m$ of order less than $j$ and is $O(a^{2m})$, so $d_m\coloneqq\sup_B\|D^jf^m\|_a$ satisfies $d_{m+1}\le(a+C\beta^m)d_m+Ca^{2m}$, and $a^{-m}d_m$ is bounded.

Write $p$ for $p\circ\iota$ and let $h\coloneqq p\circ f-\mu_\star p$. Then $h(0)=0$ and $Dh(0)=q_\star\mathcal L-\mu_\star q_\star=0$, so $h(y)=O(\|y\|^2)$ and $Dh(y)=O(\|y\|)$ on $B$. With \eqref{eq:exact-iterate-decay} and the chain rule this gives $\|h\circ f^m\|_{C^k(B)}\le Ca^{2m}$ for $0\le k\le r$, because a term that contains $Dh(f^m)$ gains a factor $a^m$ from its argument and one from a derivative of $f^m$, and a term with a higher derivative of $h$ contains at least two derivatives of $f^m$. Since $\chi_{m+1}-\chi_m=\mu_\star^{-(m+1)}h\circ f^m$ has $C^k(B)$ norm at most $Ca^m$, the sequence converges in $C^r(B)$, and summation of the tail gives \eqref{eq:chi-rate} with $\Sigma_0\coloneqq\iota(B)$. The identities $\chi_m\circ f=\mu_\star\chi_{m+1}$ and $D\chi_m(0)=\mu_\star^{-m}q_\star\mathcal L^m=q_\star$ pass to the limit.

For uniqueness, let $d$ be the difference of two such functions, written in the chart. Then $d\circ f=\mu_\star d$, $d(0)=0$ and $Dd(0)=0$, so $d(y)=o(\|y\|_a)$, and by \eqref{eq:exact-iterate-decay} $|d(x)|=a^{-m}|d(f^m(x))|\to0$ as $m\to\infty$ (on a smaller ball if one of the functions is defined only there). For $f(x)=\mu_\star x$ and $p(x)=x+x^2$ on $\R$ one finds $\chi_m(x)-\chi(x)=\mu_\star^mx^2$, so the rate cannot be improved for general seeds.
\end{proof}

\subsection{Proof of \texorpdfstring{\cref{thm:main}}{Theorem 2.3}}
\label{app:proof-ii}

\begin{proof}[Proof of part~(i)]
Let $\chi$ and $\Sigma_0$ be as in \cref{lem:return-iteration}, and set
\begin{equation}
    \psi(u)\coloneqq e^{-\lambda_\star\tau}\chi\bigl(\PhiFlow^{\tau}u\bigr)\qquad\text{for any }\tau>0\text{ with }\PhiFlow^{\tau}u\in\Sigma_0 .
    \label{eq:basin-construction}
\end{equation}
Such times exist and can be chosen locally as $C^r$ functions. Indeed, for $u_0\in\Basin$ and a real lift $\theta$ of $\Theta$ near $u_0$, the points $\PhiFlow^{kT-\theta(u_0)}u_0\in\Sigma$ converge to $u_\star$ as $k\to\infty$ by \eqref{eq:phase-tracking}. Fix $k$ such that the point lies in $\Sigma_0$. By continuity, $\tau(u)\coloneqq kT-\theta(u)$ is positive and $\PhiFlow^{\tau(u)}u\in\Sigma_0$ for $u$ in a neighborhood $V$ of $u_0$, and $u\mapsto\PhiFlow^{\tau(u)}u$ is $C^r$ on $V$. Two hitting times of $u$ are congruent to $-\Theta(u)$ modulo $T$, say $\tau_2=\tau_1+mT$ with $m\ge0$, so that $\PhiFlow^{\tau_2}u=P^m\PhiFlow^{\tau_1}u$, and $\chi\circ P=\mu_\star\chi$ with $e^{\lambda_\star T}=\mu_\star$ shows that \eqref{eq:basin-construction} does not depend on the choice. Hence $\psi$ is a well-defined $C^r$ function on $\Basin$. If $\tau'$ is a hitting time of $\PhiFlow^tu$, then $t+\tau'$ is one of $u$, which gives \eqref{eq:global-koopman-equation}. For $u\in\Sigma_0$ the times $mT$, $m\ge1$, can be used, so $\psi=\chi$ on $\Sigma_0$ and $D\psi(u_\star)=q_\star$ on $E$. Every hit of $\Sigma_0$ by a point of $\Gam$ is $u_\star$, so $\psi$ vanishes on $\Gam$, and $D\psi(u_\star)\dot\gamma(0)=0=q_\star(\dot\gamma(0))$. Since $\Xa=E\oplus\operatorname{span}\{\dot\gamma(0)\}$, $\psi$ is normalized.

Let $\widehat\psi$ be another normalized eigenfunctional with exponent $\lambda_\star$. Its restriction to $\Sigma$ near $u_\star$ is $C^1$, satisfies $\widehat\psi\circ P=\mu_\star\widehat\psi$ and has the differential $q_\star$ on $E$, so it coincides with $\chi$ near $u_\star$ in $\Sigma$ by \cref{lem:return-iteration}. Evaluating $\widehat\psi$ and $\psi$ at a late hit of $\Sigma_0$ with \eqref{eq:global-koopman-equation} gives $\widehat\psi=\psi$ on $\Basin$.

Since $\psi=\chi$ on $\Sigma_0$, \eqref{eq:laplace-rate} is \eqref{eq:chi-rate}. For the formula for $\psi_m$ after \cref{thm:main}, choose $m_0$ with $\PhiFlow^{\tau'}u\in\Sigma_0$ for $\tau'\coloneqq\tau+m_0T$. Then $\psi_m(u)-\psi(u)=e^{-\lambda_\star\tau'}(\chi_{m-m_0}-\chi)(\PhiFlow^{\tau'}u)=O(a^m)$ for $m\ge m_0$.
\end{proof}

The Floquet vector \eqref{eq:floquet-vector} is $C^{r-1}$ by positive-time regularity, and it has no zeros, because $\mathcal V(kT,0)e_\star=\mu_\star^ke_\star\ne0$ factors through $\mathcal V(s,0)$ when $kT>s>0$.

\begin{proof}[Proof of \eqref{eq:floquet-state-asymptotics}]
Fix $\varrho$ with $\rho_f<\varrho<\eta$, and $\varrho<a^2$ if $\eta=a^2$. For $x\in B$ let $x_m\coloneqq f^m(x)$ and $y_m\coloneqq Qx_m$. By \eqref{eq:exact-iterate-decay}, $\|x_m\|\le Ca^m$. Since $f(x)=\mathcal Lx+O(\|x\|^2)$ and $Q$ commutes with $\mathcal L$, $y_{m+1}=\mathcal Ly_m+O(a^{2m})$, and $\|(\restr{\mathcal L}{E_f})^j\|\le C\varrho^j$ gives
\[
    \|y_m\|\le C\Bigl(\varrho^m+\sum_{j=0}^{m-1}\varrho^{m-1-j}a^{2j}\Bigr)\le C\eta^m .
\]
Since $\chi\circ\iota$ is $C^2$ with differential $q_\star$ at $0$, $q_\star(x_m)=\chi(\iota(x_m))+O(a^{2m})=\mu_\star^m\chi(\iota(x))+O(a^{2m})$. Hence $x_m=q_\star(x_m)e_\star+y_m=\mu_\star^m\chi(\iota(x))e_\star+O(\eta^m)$, and with $\iota(x_m)=u_\star+x_m+O(a^{2m})$,
\begin{equation}
   P^m\hat u-u_\star=\mu_\star^m\chi(\hat u)e_\star+O(\eta^m),\qquad \|P^m\hat u-u_\star\|\le Ca^m,
    \label{eq:section-state-asymptotics}
\end{equation}
uniformly for $\hat u\in\Sigma_0$ and $m\ge0$.

Let $u\in\Basin$, let $\hat u\coloneqq\PhiFlow^\tau u\in\Sigma_0$ be as in \eqref{eq:basin-construction}, and write $t=\tau+mT+s$ with an integer $m\ge0$ and $s\in[T,2T)$. Then $\PhiFlow^tu=\PhiFlow^s(P^m\hat u)$ and $s\equiv t+\Theta(u)\pmod T$. The second derivatives of $\PhiFlow^s$, $s\in[T,2T]$, are bounded uniformly on a ball about $u_\star$, which we may assume to contain $\Sigma_0$, so Taylor's formula at $u_\star$ and \eqref{eq:section-state-asymptotics} give
\[
    \PhiFlow^tu-\gamma(s)=\mu_\star^m\chi(\hat u)\mathcal V(s,0)e_\star+O(\eta^m).
\]
Since $\chi(\hat u)=e^{\lambda_\star\tau}\psi(u)$ and $\mathcal V(s,0)e_\star=e^{\lambda_\star s}v(s)$, the first term on the right is $e^{\lambda_\star t}\psi(u)v(t+\Theta(u))$, and $\gamma(s)=\gamma(t+\Theta(u))$. By the proof of part~(i) the hitting time can be chosen bounded on a neighborhood of each point, hence by a constant $\tau_{\mathcal K}$ on $\mathcal K$. Then $\eta^m\le C\eta^{t/T}$ for $t\ge\tau_{\mathcal K}+T$, and for $0\le t\le\tau_{\mathcal K}+T$ the left-hand side of \eqref{eq:floquet-state-asymptotics} is bounded on $\mathcal K$ by continuity. If $\mu_\star<0$, the same substitutions show that $e^{\lambda_\star t}\psi(u)v(t+\Theta(u))=\mu_\star^m\chi(\hat u)\mathcal V(s,0)e_\star$, which is real.
\end{proof}

\begin{proof}[Proof of \eqref{eq:second-order-expansion}]
\emph{Coordinates.} The map $x\mapsto(c,y)\coloneqq(\chi(\iota(x)),Qx)\in\R\times E_f$ has the invertible derivative $(q_\star,Q)$ at $0$ and gives $C^r$ coordinates near $0$, in which
\[
    f(c,y)=\bigl(\mu_\star c,\,G(c,y)\bigr),\qquad
    G(c,y)=\mathcal L_fy+\tfrac12G_{cc}c^2+O\bigl(|c|\|y\|+\|y\|^2+|c|^3\bigr),
\]
with $\mathcal L_f\coloneqq\restr{\mathcal L}{E_f}$ and $G_{cc}\in E_f$; the first component is $\chi\circ P=\mu_\star\chi$, and $G$ has no term linear in $c$ because $Q\mathcal Le_\star=0$. Since $\rho(\mathcal L_f)=\rho_f<a^2$, the element $h_2\coloneqq(\mu_\star^2-\mathcal L_f)^{-1}\tfrac12G_{cc}$ is defined.

\emph{Iterates.} Let $(c_m,y_m)$ be the coordinates of $f^m(x)$, $x\in B$. Then $c_m=\mu_\star^mc_0$, and $y_m=O(a^{2m})$ by the previous proof with $\eta=a^2$. Using $c_{m+1}^2=\mu_\star^2c_m^2$ and $(\mu_\star^2-\mathcal L_f)h_2=\tfrac12G_{cc}$, the difference $z_m\coloneqq y_m-h_2c_m^2$ satisfies $z_{m+1}=\mathcal L_fz_m+O(a^{3m})$. With $\|\mathcal L_f^j\|\le C\varrho^j$ for $\varrho\in(\rho_f,\eta_2)$ this gives $z_m=O(\eta_2^m)$, and $z_m=O(a^{3m})$ if $\rho_f<a^3$.

\emph{Back to the state.} Let $\chi_2\coloneqq D^2(\chi\circ\iota)(0)$ and $g_2\coloneqq D^2g(0)$. From $c=q_\star(x)+\tfrac12\chi_2[x,x]+O(\|x\|^3)$ we get $x_m=c_me_\star+y_m-\tfrac12c_m^2\chi_2[e_\star,e_\star]e_\star+O(a^{3m})$, and therefore
\[
    P^m\hat u-u_\star=\iota(x_m)-u_\star=c_me_\star+c_m^2W_0+O(\eta_2^m),\qquad
    W_0\coloneqq h_2-\tfrac12\chi_2[e_\star,e_\star]e_\star+\tfrac12g_2[e_\star,e_\star]\dot\gamma(0) .
\]
For $t=\tau+mT+s$ with $s\in[T,2T)$, the third-order Taylor formula for $\PhiFlow^s$ at $u_\star$, with derivatives bounded uniformly for $s\in[T,2T]$ since $r\ge3$, gives
\[
    \PhiFlow^tu-\gamma(s)=c_m\mathcal V(s,0)e_\star+c_m^2W(s)+O(\eta_2^m),\qquad
    W(s)\coloneqq\mathcal V(s,0)W_0+\tfrac12D^2\PhiFlow^s(u_\star)[e_\star,e_\star].
\]
As in the previous proof, $c_m\mathcal V(s,0)e_\star=e^{\lambda_\star t}\psi(u)v(t+\Theta(u))$ and $c_m^2=e^{2\lambda_\star(t-s)}\psi(u)^2$. Hence \eqref{eq:second-order-expansion} holds, uniformly on $\mathcal K$, with $w(s)\coloneqq e^{-2\lambda_\star s}W(s)$, and it remains to identify $w$.

\emph{Invariance.} Take $\hat u\in\Sigma_0$ with $\chi(\hat u)\ne0$, for instance $\hat u=\iota(\varepsilon e_\star)$ with small $\varepsilon\ne0$. Expanding $P^{m+1}\hat u=\PhiFlow^T(P^m\hat u)$ with the expansion of $P^m\hat u$ and Taylor's formula for $\PhiFlow^T$, the first-order terms cancel because $c_{m+1}=\mu_\star c_m$, and $c_{m+1}^2W_0=c_m^2\bigl(M_0W_0+\tfrac12D^2\PhiFlow^T(u_\star)[e_\star,e_\star]\bigr)+O(\eta_2^m)$. Division by $c_m^2=a^{2m}\chi(\hat u)^2$ and $m\to\infty$ give, since $\eta_2<a^2$,
\[
    M_0W_0+\tfrac12D^2\PhiFlow^T(u_\star)[e_\star,e_\star]=\mu_\star^2W_0 .
\]

\emph{Periodicity and the equation for $w$.} The chain rule for $\PhiFlow^{s+T}=\PhiFlow^s\circ\PhiFlow^T$ at the fixed point $u_\star$ of $\PhiFlow^T$ gives $D^2\PhiFlow^{s+T}(u_\star)[e_\star,e_\star]=\mu_\star^2D^2\PhiFlow^s(u_\star)[e_\star,e_\star]+\mathcal V(s,0)D^2\PhiFlow^T(u_\star)[e_\star,e_\star]$, and $\mathcal V(s+T,0)=\mathcal V(s,0)M_0$. With the invariance relation, $W(s+T)=\mu_\star^2W(s)$ for $s>0$, so $w$ is $T$-periodic. Differentiating the variation-of-constants formula twice shows that $s\mapsto D^2\PhiFlow^s(u_\star)[e_\star,e_\star]$ is the mild solution with zero initial value of $\dot Y=(A+DF(\gamma))Y+D^2F(\gamma)[\mathcal V(s,0)e_\star,\mathcal V(s,0)e_\star]$, and $\mathcal V(s,0)W_0$ solves the homogeneous equation. Since $\mathcal V(s,0)e_\star=e^{\lambda_\star s}v(s)$, $W$ is a mild solution of $\dot W=(A+DF(\gamma))W+\tfrac12e^{2\lambda_\star s}D^2F(\gamma)[v,v]$, and $w$ is a $T$-periodic mild solution of \eqref{eq:w-equation}. A $T$-periodic mild solution $y$ of the homogeneous equation satisfies $M_0y(0)=\mu_\star^2y(0)$ and therefore vanishes, because $\mu_\star^2\notin\spec(M_0)$, as $\mu_\star^2\ne1$, $\mu_\star^2\ne\mu_\star$ and $\mu_\star^2=a^2>\rho_f$. So $w$ is the unique $T$-periodic solution.

\emph{The limit superior.} By \eqref{eq:second-order-expansion}, $a^{-2t/T}R(t)=\psi(u)^2w(t+\Theta(u))+O((\eta_2/a^2)^{t/T})$, and $t+\Theta(u)$ runs through all phases. Hence $\limsup_{t\to\infty}a^{-2t/T}\|R(t)\|=\psi(u)^2\max_s\|w(s)\|$.
\end{proof}

\begin{proof}[Proof of part~(iii)]
If $\Theta(u_1)\ne\Theta(u_2)$, then by \eqref{eq:phase-tracking} the distance approaches the $T$-periodic function $\|\gamma(t+\Theta(u_1))-\gamma(t+\Theta(u_2))\|$, which is bounded below by a positive constant because $\gamma$ is continuous and injective modulo $T$. For equal phases $\theta$, subtracting the expansions \eqref{eq:floquet-state-asymptotics} for $u_1$ and $u_2$ gives
\[
    \PhiFlow^tu_1-\PhiFlow^tu_2=e^{\lambda_\star t}\bigl(\psi(u_1)-\psi(u_2)\bigr)v(t+\theta)+O(\eta^{t/T}).
\]
Since $v$ is continuous, periodic and has no zeros, $\|v(s)\|$ is bounded above and below by positive constants. As $\eta<a$, the distance is therefore bounded above and below by multiples of $a^{t/T}$ for large $t$ if $\psi(u_1)\ne\psi(u_2)$, and it is $o(a^{t/T})$ if $\psi(u_1)=\psi(u_2)$.

For the rate, let $\psi(u_1)=\psi(u_2)$ and $\varrho\in(\rho_f,a)$. The coordinates $(c,y)$ of the previous proof need only $r\ge2$, and in them $f(c,y)=(\mu_\star c,G(c,y))$ with $D_yG(0,0)=\mathcal L_f$. Choose a norm on $E_f$ with $\|\mathcal L_f\|<\varrho$ and a neighborhood $N\coloneqq\{|c|<\delta,\ \|y\|<\delta\}$ on which $\|D_yG\|\le\varrho$. By \eqref{eq:exact-iterate-decay} there is $\tau\equiv-\theta\pmod T$ such that the orbits of $\PhiFlow^\tau u_1$ and $\PhiFlow^\tau u_2$ under $P$ stay in $\iota(N)$. By \eqref{eq:global-koopman-equation} the two points have the same coordinate $c=e^{\lambda_\star\tau}\psi(u_i)$, and this remains true along their orbits. By the mean value inequality in $y$ on the ball $\|y\|<\delta$, the distance of their $y$-coordinates is multiplied by at most $\varrho$ at each step, so that $\|P^m\PhiFlow^\tau u_1-P^m\PhiFlow^\tau u_2\|\le C\varrho^m$. For $t=\tau+mT+s$ with $s\in[T,2T)$, the uniform Lipschitz bound for the maps $\PhiFlow^s$ near $u_\star$ gives $\|\PhiFlow^tu_1-\PhiFlow^tu_2\|\le C\varrho^{t/T}$.
\end{proof}

\section{Numerical methods and data analysis}
\label{app:numerics}

\subsection{Discrete flow, periodic orbit and Floquet data}

In cosine space the discretized system reads $\dot{\hat u}=\Lambda\hat u+\widehat{\mathcal N}(u)$, where $\hat u$ collects the two-dimensional DCT-I coefficients of the grid values of both components, $\Lambda$ is the diagonal linear part (diffusion and, for the inhibitor of FHN, the damping $-2\epsilon$), and $\mathcal N$ is the remaining reaction term, evaluated pointwise. The coefficient functions of the ETDRK4 step $\PhiFlow_h$, $h=T/K$, are evaluated as averages over $64$ points on a circle about each $h\Lambda_k$ \cite{kassamtrefethen2005}. Replacing $\widehat{\mathcal N}(y)$ at each stage $y$ by the transform of $D\mathcal N(y)\,\delta y$, or of the second-order Taylor polynomial of $\mathcal N$, gives $J=D\PhiFlow_h(u)$ and $D^2\PhiFlow_h(u)[y,y]$; since the reaction terms are polynomials, these are the exact derivatives of the discrete step. $H^1$ norms are computed from the cosine coefficients, and spatial means by the trapezoidal rule.

The shooting method solves for $u_\star$ and $T$ on the interval, with the residual $\PhiFlow_h^K(u_\star)-u_\star$ and the phase condition $\dot\gamma(0)\cdot\delta u=0$, where $\dot\gamma(0)$ is the discretized vector field at $u_\star$, until the root mean square residual is below $10^{-12}$. The Floquet data of the interval are extended as constants in $y$ (vectors) or divided by $L_y$ (covectors). The right and the left eigenvector for $\mu_\star$ of the monodromy matrix $M$, the product of the $K$ step Jacobians, give $e_\star=v(0)$ and $q_\star$ with $q_\star e_\star=1$, and the left eigenvector for the multiplier one gives $Z(0)$, with $Z(0)\dot\gamma(0)=1$. Along the orbit $\gamma_j=\PhiFlow_h^j(u_\star)$, with $J_j=D\PhiFlow_h(\gamma_j)$,
\[
    v_{j+1}=e^{-\lambda_\star h}J_jv_j,\qquad
    q_j=e^{-\lambda_\star h}q_{j+1}J_j,\quad q_K=q_\star,\qquad
    Z_j=Z_{j+1}J_j,\quad Z_K=Z(0),
\]
which are the discrete forms of \eqref{eq:floquet-vector} and \eqref{eq:adjoint-floquet}. The second-order term is the periodic solution of $w_{j+1}=e^{-2\lambda_\star h}\bigl(J_jw_j+\tfrac12D^2\PhiFlow_h(\gamma_j)[v_j,v_j]\bigr)$; with the particular solution $g_j$ that starts from $g_0=0$, periodicity is equivalent to $(I-\mu_\star^{-2}M)w_0=g_K$, which is uniquely solvable because $\mu_\star^2$ is not a multiplier.

\subsection{Crossings and reference values}
\label{app:reference}

States at arbitrary times are obtained by full steps followed by one partial step, and $v$, $q$, $Z$ and $w$ at off-grid phases by four-point Lagrange interpolation in time. In E6 and E8 the state is first moved to the isochron and then sampled every $K/20$ steps, so that these data are used at grid points. A crossing of the probe section is detected as a change of sign of $\ell(u-u_\star)$ from negative to nonnegative over one step, near $u_\star$, and the crossing time is located by a safeguarded secant iteration on the length of a partial step, to $10^{-15}h$. The linear-isochron phase $\theta_{\mathrm{lin}}$ is computed by Newton's method.

For the reference amplitude the state is moved to the isochron by the time $\tau\in[0,T)$ with $\tau\equiv-\Theta(u)$, with the reference phase of \cref{sec:res-phase}, and the iteration \eqref{eq:section-laplace} is run with the linear and the quadratic seed. Inserting the expansions of the iterates from the proofs in \cref{app:proof-ii} into $\chi_m-\chi=\mu_\star^{-m}(p-\chi)\circ P^m$ shows that the sequence of the linear seed satisfies $\psi_m-\psi=C\nu^m+O(\eta^m)$ with $\nu=\mu_\star$ and every $\eta>\max\{\rho_f,a^2\}$; for the odd seeds of SL and of Bruss ($20\times13$), $\nu=\mu_\star^2$ and $\eta>\max\{\rho_f,a^3\}$ (\cref{app:symmetry}). We remove the leading term,
\[
    E_m\coloneqq\psi_m+(\psi_m-\psi_{m-1})\frac{\nu}{1-\nu}=\psi+O(\eta^m),
\]
and take as reference value $E_m$ at the depth where its successive differences are smallest, before amplified rounding errors take over; the quadratic seed is treated in the same way.

\subsection{Discretization errors}
\label{app:resolution}

The resolution study uses the moderate and the farther state; \cref{tab:accuracy} lists the largest changes of $\psi$. The time discretization is of fourth order. Halving $K$ changes $T$ and $\mu_\star$ $13$ to $17$ times as much as doubling it, and $\psi$ $16$ times (SL) and $13$ times (FHN) as much, where an exact fourth-order error gives the factor $16$. The time discretization error of the amplitudes, about $16/15$ of their change when $K$ is doubled, is therefore $4\times10^{-10}$ in SL and $1.3\times10^{-5}$ (moderate state) and $4.8\times10^{-5}$ (farther state) in FHN. In the Brusselator the changes with $K$ ($2\times10^{-9}$ at most in Bruss ($20\times13$)) lie below the agreement of the two seeds and are upper bounds, because the initial states are cosine polynomials of low order, without the fast transients that carry most of the time-stepping error.

In SL and the Brusselator the orbit is spatially uniform, so that the period and the multipliers do not depend on $N_x$ and $N_y$ to rounding accuracy, and the resolution enters only through the initial states. The changes of $\psi$ are at or below the agreement of the two seeds. The FHN orbit does not depend on $y$ either, and its amplitudes change little with $N_y$. Along $x$, the spatial error of $T$ and $\mu_\star$ decreases only like $N_x^{-2}$, about $5\times10^{-6}$ at $N_x=256$, because the even extension of $\beta(x)$ across the boundary has a kink and its cosine coefficients decay algebraically. The amplitudes converge more slowly. From $N_x=192$ to $256$ and from $256$ to $320$ they change, relative to $|\psi|$, by $1.3\times10^{-5}$ and $7.3\times10^{-6}$ (moderate state) and by $2.5\times10^{-5}$ and $1.3\times10^{-5}$ (farther state), and a power law in $N_x$ fitted to these changes gives a spatial error of $3\times10^{-5}$ and $4\times10^{-5}$ at $N_x=256$. Spatial and time discretization errors together stay below $10^{-4}$, which we quote as the accuracy of the FHN amplitudes.

Two independent checks support these numbers. In SL, a Strang splitting scheme with exact reaction and diffusion steps in the co-rotating frame and Richardson extrapolation in the time step gives amplitudes of the moderate and the farther state that agree with the ETDRK4 values to $4\times10^{-10}$. In the Brusselator, spatially uniform initial states stay uniform, so their amplitude is that of the kinetics. For three such states on the rectangle $9\times6$, an adaptive eighth-order Runge--Kutta computation for the ordinary differential equation agrees with the amplitude computed for the partial differential equation to $2\times10^{-7}$--$10^{-6}$, close to the floor of the former.

\subsection{Symmetry accelerations in SL}
\label{app:symmetry}

In SL the periodic orbit is spatially uniform. The reflections $S:u(x,y)\mapsto u(L_x-x,y)$ and $S_y:u(x,y)\mapsto u(x,L_y-y)$ and the rotations $\mathcal R_\phi:W\mapsto e^{i\phi}W$ commute with the semiflow, and complex conjugation $\mathcal C:W\mapsto\overline W$ commutes with $\PhiFlow^T$, because $e^{2i\omega_0t}\,\overline{W(t)}$ is the solution with the initial value $\overline{W(0)}$ and $e^{2i\omega_0T}=1$. Hence $\Theta\circ S=\Theta\circ S_y=\Theta$, $\Theta\circ\mathcal C=-\Theta$ and $\Theta\circ\mathcal R_\phi=\Theta+\phi/\omega_0$; $S$, $S_y$ and $\mathcal C$ fix $u_\star$, map the isochron $\Sigma$ into itself and, by uniqueness of the graph representation, commute with the chart $\iota$ of \cref{app:proofs}. The slowest Floquet vector, the phase mode $(1,0)$, is odd under $S$ and $\mathcal C$ and even under $S_y$. Hence $q_\star\circ S=q_\star\circ\mathcal C=-q_\star$, and $-\psi\circ S$ is a normalized eigenfunctional, so that $\psi\circ S=-\psi$ by the uniqueness in \cref{thm:main}\,(i); in the same way $\psi\circ\mathcal R_\phi=\psi$, since $q(s)=q_\star\circ\mathcal R_{-\omega_0s}$. All maps are smooth, because every $r$ is admissible for \eqref{eq:rd}.

\paragraph{Linear seed.} The linear seed $p(u)=q_\star(u-u_\star)$ is odd under $S$, and $\rho_f<a^2$. On $\Sigma_0\cap S\Sigma_0$, which $P$ maps into itself, the iterates $\chi_m$ are odd under $S$, and so are $\chi$ and $d\coloneqq p-\chi$, which vanishes at $u_\star$ together with its differential. Differentiating $d\circ S=-d$ twice at $u_\star$ in the direction $Se_\star=-e_\star$ gives $D^2d(u_\star)[e_\star,e_\star]=0$. Along $P^m\hat u$ the component transverse to $e_\star$ is $O(a^{2m})$ by the proof of \eqref{eq:second-order-expansion}, so the other quadratic terms of $d$ and its cubic Taylor remainder are $O(a^{3m})$. Hence $\chi_m-\chi=\mu_\star^{-m}d\circ P^m=O(a^{2m})$, the factor $a^2$ of \cref{sec:res-amplitude}; the quadratic seed is not odd, and its factor is $a$. The same argument applies to Bruss ($20\times13$), whose uniform orbit is fixed by $S$, whose slowest mode $(1,0)$ is odd under $S$, and which has $\rho_f<a^2$.

\paragraph{Linear isochron.} The phase sensitivity of the uniform orbit is $Z(s)[\delta]=\omega_0^{-1}\langle\operatorname{Im}(e^{-i\omega_0s}\delta)\rangle$, so that $\theta_{\mathrm{lin}}(u)=\omega_0^{-1}\arg\langle W\rangle$. The difference $\Delta\coloneqq\theta_{\mathrm{lin}}-\Theta$, taken in a local lift, is invariant under $\mathcal R_\phi$, $S$ and $S_y$, odd under $\mathcal C$, and its differential vanishes on $\Gam$. By rotation invariance, $\Delta(\PhiFlow^{nT}u)=\Delta(\hat x_n)$ with $\hat x_n=P^n\hat x_0\in\Sigma$. We group the coordinates of $\hat x_n-u_\star$ along the transverse modes of the co-rotating frame by their parities under $(\mathcal C,S,S_y)$. A phase mode $i\cos(k\pi x/L_x)\cos(l\pi y/L_y)$ has the parities $(-1,(-1)^k,(-1)^l)$, and a modulus mode $(1,(-1)^k,(-1)^l)$. The Taylor terms of $P$ map products of coordinates into the class of the product of their parities. By an induction as in the proof of \eqref{eq:second-order-expansion}, the coordinates of a class therefore decay by every factor larger than the multipliers of the class and than the products of the factors of the classes that generate it. The class $(-,-,+)$ of the slow coordinate $c_n$ is $O(a^n)$. The class $(+,+,+)$ is generated by $c_n^2$ and is $O(a^{2n})$, since the multipliers of the modulus modes are $e^{-4\pi}$ or smaller. The class $(-,+,+)$, whose slowest mode is the phase mode $(2,0)$ with multiplier $a^4$, is $O(a^{4n})$, and the class $(+,-,+)$, generated by the classes $(-,-,+)$ and $(-,+,+)$, is $O(a^{5n})$. The classes that are odd under $S_y$ are $O(a^{2.47n})$ for $(-,+,-)$, which contains the phase mode $(0,1)$ with multiplier $\rho_f=a^{2.47}$, $O(a^{3.47n})$ for $(-,-,-)$ and $(+,-,-)$, and $O(a^{4.47n})$ for $(+,+,-)$. A monomial in $\Delta$ belongs to the class $(-,+,+)$ and has degree at least two, which excludes all powers of $c_n$. The leading ones, $c_n$ times $(+,-,+)$, $(+,+,+)$ times $(-,+,+)$, and $c_n^2$ times $(-,+,+)$, are $O(a^{6n})$, and those that contain a class odd under $S_y$ contain two such factors and are $O(a^{6.9n})$. Hence $\Delta(\hat x_n)=O(a^{6n})$, the observed factor $a^6$.

\paragraph{Actual return times.} The crossing states of the probe section are $x_m=\mathcal R_{\phi_m}(u_\star+\xi_m)$ with $u_\star+\xi_m\in\Sigma$ and $\phi_m=\omega_0\Theta(x_m)=O(a^m)$, and the coordinates of $\xi_m$ decay like those of $\hat x_n-u_\star$. Since $\psi(x_m)=\psi(u_\star+\xi_m)$, and since $q_\star$, being odd under $S$, vanishes on uniform states, the linear seed $p$ gives
\[
    (p_{\mathcal S}-\psi)(x_m)=(\cos\phi_m-1)\,q_\star(\xi_m)+\sin\phi_m\,q_\star(i\xi_m)+(p-\psi)(u_\star+\xi_m).
\]
The first term is $O(a^{3m})$. The functional $q_\star(i\,\cdot)$ is even under $\mathcal C$ and $S_y$ and odd under $S$, so it involves only the class $(+,-,+)$, and the second term is $O(a^{6m})$. The last term is $O(a^{3m})$, as in the paragraph on the linear seed. Hence $(p_{\mathcal S}-\psi)(x_m)=O(a^{3m})$, and with $|e^{-\lambda_\star s_m}|\le Ca^{-m}$ the error of \eqref{eq:any-section} is $O(a^{2m})$, as observed. Without the rotation symmetry, as in Bruss ($20\times13$), the phase offset of the crossing states contributes a term $\phi_m\,q'(0)[\xi_m]=O(a^{2m})$ before the multiplication by $a^{-m}$, and the factor is the generic $a$.

\FloatBarrier
{\small
\setlength{\bibsep}{2pt plus 1pt}
\bibliographystyle{ctp}
\bibliography{references}
}

\end{document}